\documentclass[11pt,twoside]{article}
\usepackage[T1]{fontenc}
\usepackage{lmodern}
\usepackage{amsmath,amssymb,amsthm,booktabs,array}
\usepackage[a4paper,textwidth=160mm,textheight=242mm,centering,
            headheight=15pt,headsep=6mm,footskip=10mm]{geometry}
\usepackage{enumitem,microtype,fancyhdr}
\usepackage[bookmarksnumbered=true,bookmarksopen=true,bookmarksopenlevel=1,
            hidelinks,pdfdisplaydoctitle=true]{hyperref}
\hypersetup{pdftitle={Left-invariant metrics of negative Ricci curvature on complex semisimple Lie groups},
            pdfauthor={Shaoqiang Deng and Zhigang Li},
            pdfsubject={Differential geometry of Lie groups}}
\setlist[enumerate]{leftmargin=2.25em,topsep=4pt,itemsep=2pt,parsep=0pt}
\setlist[itemize]{leftmargin=1.8em,topsep=4pt,itemsep=2pt,parsep=0pt}

\newtheorem{theorem}{Theorem}[section]
\newtheorem{corollary}[theorem]{Corollary}
\newtheorem{lemma}[theorem]{Lemma}
\newtheorem{proposition}[theorem]{Proposition}
\numberwithin{equation}{section}
\newcommand{\R}{\mathbb R}
\newcommand{\C}{\mathbb C}
\newcommand{\sLC}{\mathrm{SL}(2,\C)}
\newcommand{\pLC}{\mathrm{PSL}(2,\C)}
\newcommand{\sla}{\mathfrak{sl}_2(\C)}
\newcommand{\Ric}{\operatorname{Ric}}
\newcommand{\tr}{\operatorname{tr}}
\newcommand{\ad}{\operatorname{ad}}
\newcommand{\diag}{\operatorname{diag}}
\newcommand{\doi}[1]{\href{https://doi.org/#1}{\nolinkurl{doi:#1}}}
\newcommand{\gR}{\mathfrak g_{\R}}
\newcommand{\one}{\mathbf{1}}
\newcommand{\ttt}{\mathfrak t}
\newcommand{\kk}{\mathfrak k}
\newcommand{\ii}{\mathrm i}
\newcommand{\cof}{\operatorname{cof}}
\newcommand{\adj}{\operatorname{adj}}
\newcommand{\re}{\operatorname{Re}}
\newcommand{\im}{\operatorname{Im}}
\newcommand{\rank}{\operatorname{rank}}
\renewcommand{\arraystretch}{1.12}
\allowdisplaybreaks[1]
\title{\Large\bfseries Left-invariant metrics of negative Ricci curvature\\
       on complex semisimple Lie groups}
\author{Shaoqiang Deng \and Zhigang Li}
\date{}

\begin{document}
\maketitle

\begin{abstract}
We prove that a connected complex semisimple Lie group of positive
dimension admits a left-invariant Riemannian metric of negative Ricci
curvature if and only if its total complex rank is at least two.
For $\mathrm{SL}(2,\mathbb C)$ and $\mathrm{PSL}(2,\mathbb C)$, every
left-invariant Riemannian metric has a strictly positive Ricci direction.
The construction uses the root system of a compact real form and does not
require the classification of simple Lie algebras. We also determine
which orthogonality patterns among the simple ideals are realizable.
In particular, for a product of at least two complex rank-one groups,
shortening a single direction of a suitable product metric yields
negative definite Ricci curvature. Alternatively, one can lengthen
at most two directions, regardless of the number of factors.
For quasi-split real semisimple Lie groups, the same construction gives
a complete criterion. Among nonzero quasi-split real semisimple Lie
algebras, strict negativity fails only for
$\mathfrak{sl}_2(\mathbb R)$ and $\mathfrak{sl}_2(\mathbb C)$.
\end{abstract}

\noindent{\small\textit{2020 Mathematics Subject Classification.}
Primary 53C30. Secondary 53C21, 17B20.}

\section{Introduction}\label{sec:intro}

Neither $\sLC$ nor $\pLC$ admits a left-invariant Riemannian metric
of nonpositive Ricci curvature. Nevertheless, the product of any two
of these groups admits one of strictly negative Ricci curvature. We prove
that these two groups exhaust the exceptions among connected complex
semisimple Lie groups of positive dimension, and we describe how a
metric on a product can overcome the obstruction on its factors.

Let $G$ be such a group, with complex Lie algebra
$\mathfrak g=\mathfrak g_1\oplus\cdots\oplus\mathfrak g_s$ decomposed
into simple ideals. Its complex rank is
$\sum_{j=1}^s\rank_{\C}\mathfrak g_j$.
Left-invariant metrics on $G$ correspond to arbitrary real inner products
on the underlying real Lie algebra $\gR$. For symmetric or Hermitian
forms and matrices, $A\le B$ means that $B-A$ is positive semidefinite,
and $A<B$ means that it is positive definite. Thus $\Ric_g<0$ means
$\Ric_g(X,X)<0$ for every $X\ne0$, and $\Ric_g\le0$ means
$\Ric_g(X,X)\le0$ for every $X$.

\begin{theorem}\label{thm:main}
The following conditions are equivalent.
\begin{enumerate}[label=\textup{(\roman*)}]
\item $G$ admits a left-invariant Riemannian metric with $\Ric_g<0$.
\item $G$ admits a left-invariant Riemannian metric with $\Ric_g\le0$.
\item $\rank_{\C}G\ge2$.
\end{enumerate}
In complex rank one the Lie algebra is necessarily $\sla$ and $G$ is
either $\sLC$ or $\pLC$. On either group every left-invariant metric
$g$ satisfies $\Ric_g(X,X)>0$ for some nonzero $X$.
\end{theorem}

The criterion is invariant under passage to a central quotient. Indeed,
a left-invariant metric is determined by an inner product on the common
Lie algebra, and any such inner product extends by left translations to
every connected Lie group with that algebra. In rank one the two root
spaces and the Cartan line form a Lie algebra isomorphic to $\sla$, and
the simply connected group $\sLC$ has center $\{\pm I\}$
\cite[Ch.~II]{Knapp}.

\subsection{Background}
In 1976 Milnor asked which connected Lie groups admit a
left-invariant metric with nonpositive Ricci curvature, and which
admit one with strictly negative Ricci curvature
\cite[p.~301]{Milnor}. The questions have different answers even for
simple groups. On $\mathrm{SL}(2,\R)$ a nonpositive Ricci tensor can
occur, but a negative definite one cannot \cite[\S4]{Milnor}. At the
time it was unclear whether any higher-dimensional simple Lie group
admitted a left-invariant metric with nonpositive Ricci curvature.

Leite and Dotti de Miatello constructed metrics of negative Ricci
curvature on $\mathrm{SL}(n,\R)$ for $n\ge3$ in 1982 \cite{LD}.
For complex simple groups Dotti, Leite and Miatello announced a
sufficient condition in terms of root lengths in 1983
\cite[p.~68]{DLM83} and published the construction in 1984
\cite{DLM}. Their criterion left eight types untreated, namely
\begin{equation}\label{eq:omitted}
 A_1,\quad A_2,\quad B_2=C_2,\quad B_3,\quad C_3,\quad C_4,\quad C_5,\quad G_2 .
\end{equation}
See also E.~A.~Lauret and C.~E.~Will \cite[(1.1)]{LW}.
Theorem~\ref{thm:main} shows that $A_1$ is exceptional and gives a single
construction covering the other seven types.

J.~Lauret and C.~E.~Will \cite[\S2.2]{JLW} singled out $\sLC$ and asked
whether the existence of such a metric on a semisimple group forces its
existence on every simple factor. For real Lie algebras, Li
\cite[Theorem~3.1]{Li} showed that one may adjoin
$\mathfrak{sl}_2(\R)$ to a nonzero algebra that already carries a
metric of negative Ricci curvature. In particular $\mathrm{SL}(2,\R)\times\mathrm{SL}(3,\R)$
answers the factor question in the negative \cite[Corollary~3.3]{Li}.
In the complex case we obtain a product with negative Ricci curvature
in which \emph{every} simple factor fails to admit such a metric.
In fact, we determine precisely which nonorthogonality graphs can be
realized.
Subsection~\ref{sec:attach} also gives a counterpart to Li's construction
for $\sLC$ when the other Lie algebra has abelianization of
dimension at least two.

\subsection{Orthogonality of the simple ideals}
Associate with $g$ the graph on $\{1,\ldots,s\}$ in which
\[
 i\sim j\quad\Longleftrightarrow\quad
 i\ne j\quad\text{and}\quad
 g|_{\mathfrak g_i\times\mathfrak g_j}\ne0 .
\]
Fix compact real forms $\kk_i$ of the ideals and put
$\kk=\bigoplus_i\kk_i$.

\begin{theorem}\label{thm:graph}
A simple graph is the nonorthogonality graph of a metric with
$\Ric_g<0$ if and only if every vertex whose ideal is isomorphic to
$\sla$ has a neighbor. The criterion is the same for $\Ric_g\le0$.

For every such graph the metric can be chosen so that $\kk\perp\ii\kk$
and every pairing between distinct ideals is generated by one real
coordinate in each ideal. Specifically, fix nonzero real covectors
$\xi_i$ on $\ii\kk_i$ and extend them by zero on $\kk_i$. Then there
is a metric with $\Ric_g<0$ and
\begin{equation}\label{eq:linepair}
 g(X_i,X_j)=a_{ij}\xi_i(X_i)\xi_j(X_j)
 \qquad (X_i\in\mathfrak g_i,\ X_j\in\mathfrak g_j,\ i\ne j)
\end{equation}
where $a_{ij}=a_{ji}$ is zero off the edges. The signs on the
edges can be prescribed arbitrarily.

One can also prescribe the absolute values of the edge coefficients on
any connected component that either contains a simple ideal of rank at
least two, admits a proper three-coloring, or has all edge signs
negative.
\end{theorem}

The last assertion gives sufficient conditions for prescribing the
coefficients. If $r$ ideals are isomorphic to $\sla$ and the total
complex rank is at least two, the minimum number of nonorthogonal pairs
is therefore $\lceil r/2\rceil$. Indeed, each edge accounts for at most
two of the $r$ vertices; this bound is attained by pairing them off and,
when $r$ is odd, joining the remaining vertex to any other vertex.

\begin{corollary}\label{cor:product}
Suppose the total complex rank is at least two. There exist an inner
product $g_0$ making the simple ideals mutually orthogonal and a real
covector $\eta$ such that
\[
 g=g_0-\eta\otimes\eta>0,\qquad \Ric_g<0 .
\]
One may take $\eta=0$ precisely when no ideal is isomorphic to $\sla$.
If such an ideal occurs, a prescribed real covector $\eta$ with
$\eta|_{\kk}=0$ works if and only if its restriction is nonzero on at
least two simple ideals and on every ideal isomorphic to $\sla$.

One may instead start from a suitable product metric and increase it.
There exist an inner product $h_0$ with mutually orthogonal simple ideals
and two real covectors $\eta_1,\eta_2$ such that
\[
 h=h_0+\eta_1\otimes\eta_1+\eta_2\otimes\eta_2,\qquad \Ric_h<0 .
\]
\end{corollary}
\begin{proof}[Proof of the first assertion]
Here the support of $\eta$ is the set of indices $i$ for which
$\eta|_{\mathfrak g_i}\ne0$. The graph of $g_0-\eta\otimes\eta$ is
complete on this support and has no other edges. For sufficiency use
Theorem~\ref{thm:graph} with $\xi_i=\eta|_{\mathfrak g_i}$ on the
support and arbitrary nonzero covectors on $\ii\kk_i$ elsewhere.
Take $a_{ij}=-1$ on every edge. Then $g_0=g+\eta\otimes\eta$
has the required orthogonality.
\end{proof}

When $\eta\ne0$, one can thus start with a product metric, leave it
unchanged on $\ker\eta$, and shorten the line perpendicular to $\ker\eta$. In the
opposite direction, one can lengthen at most two mutually perpendicular
directions, regardless of how many factors are present. This follows by
diagonalizing $h-h_0$ relative to $h_0$. We prove the second assertion
at the end of
Subsection~\ref{sec:limit}.

\smallskip\noindent\emph{Example on $\sLC\times\sLC$.}
In each copy of $\mathfrak{su}(2)$ use a basis $T_j,X_j,Y_j$ with
$[T_j,X_j]=Y_j/\sqrt2$ and its cyclic permutations. Denote the
coordinates on the two copies together by $z,x,y\in\R^2$. Let the
compact real form be orthogonal to its imaginary copy, and use the
following squared norms in the corresponding coordinates.
\begin{align*}
 \kk:\quad & u^2|z|^2+|x|^2+|y|^2,\\
 \ii\kk:\quad & u|z|^2+(1+15u/4)(|x|^2+|y|^2)
             +\tfrac{u^2}8(|y|^2-|x|^2)+\tfrac12(\zeta_1-\zeta_2)^2,
 \qquad \zeta_j=\frac{z_j+2u^2x_j}{\sqrt{1+4u^4}} .
\end{align*}
For all sufficiently small $u>0$ the Ricci tensor is negative definite.
Indeed this is \eqref{eq:tilt} below with $P$ the orthogonal
projection onto $\R(1,-1)$, $\tau=1/2$ and $F=0$. The identity
$\tfrac12(\zeta_1-\zeta_2)^2=\zeta_1^2+\zeta_2^2-\tfrac12(\zeta_1+\zeta_2)^2$
exhibits the single direction that has been shortened.

\begin{corollary}\label{cor:frames}
Let $M_1,\ldots,M_s$ be closed, oriented hyperbolic three-manifolds,
and let $F^+M_j$ denote the oriented orthonormal frame bundle.
For $s\ge2$ the manifold
\[
       \prod_{j=1}^s F^+M_j \ \simeq\
       \prod_{j=1}^s \big(M_j\times\mathrm{SO}(3)\big)
\]
carries a locally homogeneous metric of strictly negative Ricci
curvature obtained by shortening a single direction of a product
metric. For $s=1$, every metric induced by a left-invariant metric on
$\pLC$ has a direction of positive Ricci curvature.
\end{corollary}
\begin{proof}
The group $\operatorname{Isom}^+(\mathbb H^3)=\pLC$ acts transitively
on oriented orthonormal frames. Since the stabilizer of a point acts as
the full rotation group on its tangent space, the stabilizer of a frame
is trivial, so the action is simply transitive. Thus
$M_j=\Gamma_j\backslash\mathbb H^3$ gives
$F^+M_j=\Gamma_j\backslash\pLC$. The displayed diffeomorphism follows
from the parallelizability of each $M_j$ \cite{BL}. The inner products
and the covector
in Corollary~\ref{cor:product} extend by left translations and descend
under $\prod_j\Gamma_j$. The quotient map is a local isometry.
The last assertion follows from Theorem~\ref{thm:main}.
\end{proof}

\subsection{Quasi-split real groups}
A real semisimple Lie algebra $\mathfrak l$ is \emph{quasi-split}
if, in a Cartan decomposition $\mathfrak l=\kk\oplus\mathfrak p$,
the centralizer $\mathfrak m=Z_{\kk}(\mathfrak a)$ of a maximal
abelian subspace $\mathfrak a\subset\mathfrak p$ is abelian
\cite[Ch.~VI, Problem~33]{Knapp}. This includes split real forms,
where $\mathfrak m=0$, and complex semisimple algebras viewed as
real, where $\mathfrak a=\ii\ttt$ and $\mathfrak m=\ttt$.
In this subsection, $\sla$ is regarded as the six-dimensional real
Lie algebra.

\begin{samepage}
\begin{theorem}\label{thm:quasi}
Let $G$ be a connected Lie group with nonzero quasi-split real
semisimple Lie algebra $\mathfrak l$.
\begin{enumerate}[label=\textup{(\roman*)}]
\item A left-invariant metric with $\Ric_g<0$ exists unless
$\mathfrak l$ is isomorphic to $\mathfrak{sl}_2(\R)$ or $\sla$; in
these two cases no such metric exists.
\item A left-invariant metric with $\Ric_g\le0$ exists if and only if
$\mathfrak l\not\simeq\sla$.
\end{enumerate}
For strict negativity, a prescribed graph of nonorthogonal pairs is
realizable precisely when every simple ideal of either exceptional type
has a neighbor in it. For nonpositivity, only the $\sla$-vertices need
neighbors.
\end{theorem}
\end{samepage}

Thus the split real forms of types $C_2$ and $G_2$ both admit
negative Ricci metrics. These are the other two cases singled out
alongside $\sLC$ in \cite[\S2.2]{JLW}. We give the metrics in
Subsection~\ref{sec:quasi}. The theorem also applies to
$\mathrm{SL}(2,\R)\times\sLC$.

\smallskip\noindent\emph{A six-dimensional example.}
Here is a metric on $\mathrm{SL}(2,\R)\times\mathrm{SL}(2,\R)$
with no small parameter. In each factor take a basis with
$[T,X]=Y$, $[Y,T]=X$, $[X,Y]=-T$. Group the coordinates by letter
and set
\[
 g=\diag(2I_2,M,5I_2),\qquad
 M=\begin{pmatrix}4&-2\\-2&4\end{pmatrix}.
\]
The only pairing between factors is $g(X_1,X_2)=-2$. Both diagonal
entries of $M^{-1}$ are $1/3$. For instance, each $T$-diagonal entry
of $2\Ric_g$ is $2+(2^2-5^2)/(3\cdot5)-4/5=-1/5$.
The full matrix from \eqref{eq:ric} is
\[
 2\Ric_g=\diag\left(-I_2/5,\ (M^2-49I_2)/10,\ -I_2/2\right)<0,
\]
since the eigenvalues of $M$ are $2,6$. In particular the two
semisimple algebras $\mathfrak{sl}_2(\R)^{\oplus2}$ and $\sla$
have the same complexification but opposite answers to the strict
existence question.

\subsection{An explicit metric for the seven simple types}
Here is the construction for any complex simple Lie algebra of rank
at least two. Let $b=-B_{\kk}$ be the negative of the Killing form
of $\kk$. Decompose $\kk=\ttt\oplus V$ orthogonally, with $\ttt$ a
maximal toral subalgebra, and transport $b$ to $\ii\kk$. In a unitary root
basis of $V_{\C}$ paired by conjugation, regard the roots as real
frequencies $\alpha\in\ttt^*$ and count both signs. Set
\begin{equation}\label{eq:explicit}
 K=\diag_\alpha\frac{9}{8|\alpha|^2},\qquad
 C_{\alpha\beta}=
 \begin{cases}
  -1/(2|\alpha-\beta|^2)&\text{if }\alpha\ne\beta,\\
  0&\text{if }\alpha=\beta.
 \end{cases}
\end{equation}
Simultaneous reversal of the two roots leaves both $K$ and $C$ unchanged.
Thus the operators are real and symmetric. Make the four
summands orthogonal with the following metric operators relative to $b$.
\begin{equation}\label{eq:ansatz}
 \begin{array}{c|cccc}
 &\ttt& V&\ii\ttt&\ii V\\ \hline
 g_u&u^2I&I+u^2 C&uI&I+uK
 \end{array}
\end{equation}
For all sufficiently small $u>0$ this gives $\Ric_{g_u}<0$.
The term $uK$ balances the Ricci curvatures of the two copies of
each root plane. The smaller perturbation $u^2C$ breaks the toral
symmetries. Its effect on the torus becomes visible after rescaling
the compact toral vectors by $u^{-2}$.

Section~\ref{sec:roots} proves the construction and extends it to
direct sums. For each root $\alpha$ of a higher-rank simple ideal, one
root sum $\alpha+\beta$ supplies the estimate needed there. For an
$\sla$ ideal no such sum exists, and a neighboring ideal supplies the
missing direction instead. The converse for the remaining complex
rank-one case, $\sla$, is a question about an arbitrary real metric in
dimension six. Section~\ref{sec:normal} introduces the two unitary
frames used to answer it.

\section{A construction using the roots}\label{sec:roots}

We prove the sufficiency in Theorem~\ref{thm:graph}. Taking the
complete graph then proves the existence assertion of
Theorem~\ref{thm:main}. The case of a single simple ideal of rank at
least two is included by taking a single vertex.

\subsection{The two root estimates}
Use the notation of \eqref{eq:ansatz} on the direct sum, with
$\ttt=\bigoplus_j\ttt_j$ and $V=\bigoplus_j V_j$. Write
$J_A=\ad_A|_V$ for $A\in\ttt$. Choose a $b$-orthonormal basis of the
complexification $V_\C$ for the Hermitian extension of $b$ with
\[
 J_A e_\alpha=\ii\alpha(A)e_\alpha,\qquad
 e_{-\alpha}=\overline{e_\alpha}.
\]
Each root space has complex dimension one \cite[Ch.~II]{Knapp}.
Identify $\ttt^*$ with $\ttt$ via $b$ and put $d_\alpha=|\alpha|^2$.
On a simple ideal with root system $\Delta$ and toral part
$\ttt_j$ we have
\begin{equation}\label{eq:isotropy}
 \sum_{\alpha\in\Delta}\alpha(A)^2=-\tr_{\kk_j}(\ad_A^2)=|A|^2
 \quad(A\in\ttt_j).
\end{equation}
Thus $d_\alpha\le1/2$, with equality in type $A_1$.

\begin{lemma}\label{lem:projection}
On a simple ideal of rank at least two, $d_\alpha\le1/3$ and
\begin{equation}\label{eq:rootdiff}
 \sum_{\substack{\alpha,\beta\in\Delta\\\alpha\ne\beta}}
 \frac{(\alpha(A)-\beta(A))^2}{|\alpha-\beta|^4}
 \ge (2|\Delta|-3)|A|^2\ge9|A|^2 .
\end{equation}
The sum is over ordered pairs.
\end{lemma}
\begin{proof}
Fix $\alpha$. Some $\beta\ne\pm\alpha$ has $\alpha+\beta\in\Delta$.
Otherwise both root spaces for $\pm\alpha$ would commute with all
remaining root spaces. By the Jacobi identity their bracket would also
commute with all remaining root spaces, making the $\mathfrak{sl}_2$
they generate a proper ideal. The root system is reduced, so
$\alpha,\beta,\alpha+\beta$ and their negatives are six distinct roots.
With $x=\alpha(A)$ and $y=\beta(A)$, we obtain
\[
 |A|^2\ge2\big(x^2+y^2+(x+y)^2\big)=3x^2+(x+2y)^2.
\]
This gives $d_\alpha\le1/3$.

The numerators in \eqref{eq:rootdiff} sum to $2|\Delta||A|^2$ by
\eqref{eq:isotropy} and $\sum_\alpha\alpha=0$. For
$\beta\ne\pm\alpha$, we have
$(\alpha(A)-\beta(A))^2\le2\alpha(A)^2+2\beta(A)^2\le|A|^2$,
hence $|\alpha-\beta|\le1$. Only opposite pairs can decrease the
sum upon division. Their numerators sum to $4|A|^2$ and
$|2\alpha|^4\le4$, so the loss is at most $3|A|^2$.
\end{proof}

\subsection{The matrix that pairs the ideals}\label{sec:graphs}
The construction has two scales. We first choose a positive
semidefinite symmetric operator on the torus. Its kernel will supply the
directions that shrink with the metric parameter $u$. Its
off-diagonal entries will prescribe the pairings between ideals.

Work on one connected component and choose a unit vector
$T_j\in\ttt_j$ for each vertex. We will use a symmetric operator
$P$ on $\ttt$ supported on the span of these vectors. Write
$\Pi$ for the orthogonal projection onto $\ker P$ and
$p_j=\langle PT_j,T_j\rangle$. The required conditions are
\begin{equation}\label{eq:propertyP}
 P\ge0,\qquad \Pi T_j\ne0\quad\text{for every }j,\qquad
 p_j\ge\tau\quad\text{if }\mathfrak g_j\simeq\sla ,
\end{equation}
where $0<\tau<1$ and
\begin{equation}\label{eq:propertynorm}
 \left(\tau^2+\frac1{4-3\tau}\right)\|P/\tau\|_{\rm op}^2<4 .
\end{equation}
The last condition comes from a Schur complement in
\eqref{eq:tiltlimit}. The kernel condition ensures
$|\Pi\alpha|>0$ for every root. Indeed in the $j$-th ideal write
$\alpha=\alpha^\perp+\alpha(T_j)T_j$. Then
$\Pi\alpha^\perp=\alpha^\perp$ and $\alpha^\perp\perp\Pi T_j$.

For a single vertex of rank at least two, take $P=0$.
Otherwise form the symmetric matrix $H$ with zero diagonal and
$H_{ij}=-a_{ij}\|\xi_i\|\|\xi_j\|$ for $i\ne j$, using the dual norms
with respect to $b$. Allow changes to the diagonal of $H$ and let $\rho>0$
be its largest eigenvalue. We put
\begin{equation}\label{eq:graphP}
 P=\tau(I-H/\rho)
 \quad\text{on }\operatorname{span}\{T_j\},\qquad P=0
 \quad\text{on its orthogonal complement}.
\end{equation}

\smallskip\noindent\emph{Negative edge coefficients.}
Here we keep the diagonal zero. Since $H$ has nonnegative entries,
$|v^tHv|\le w^tHw$ for $w_i=|v_i|$. Thus $\|H\|_{\rm op}=\rho$
and a nonnegative eigenvector exists for $\rho$. It has no zero
entry by connectedness. We can take $\tau=1/2$ since
$\|P/\tau\|_{\rm op}\le2$. This case suffices for the existence
assertion in Theorem~\ref{thm:main}.

\smallskip\noindent\emph{Prescribed signed coefficients.}
For a prescribed sign pattern, it suffices to arrange
\[
 H_{jj}\le0\quad\text{at the }A_1\text{ vertices},\qquad
 \lambda_{\min}(H)>-3\rho .
\]
Indeed $\|P/\tau\|_{\rm op}<4$, so \eqref{eq:propertynorm} holds
for small $\tau$. If there is a higher-rank vertex, choose its
diagonal entry large and positive, leaving the others zero.
This increases $\rho$ without decreasing the smallest eigenvalue.
For a three-colorable graph keep all diagonal entries zero.
Let $U$ be diagonal with distinct cube roots of unity for distinct
colors. Then
\[
 H+UHU^*+U^*HU=0,
 \qquad H\ge-2\rho I .
\]
If only signs are prescribed, make one edge dominant. A matrix
supported on a single edge has extreme eigenvalues $\rho,-\rho$.
Giving the other edges sufficiently small nonzero entries of the
required signs preserves the strict inequality. In all cases, a sufficiently
small decrease of each diagonal entry preserves $\lambda_{\min}(H)>-3\rho$
and keeps $H_{jj}\le0$ at every $A_1$ vertex.

A perturbation can also be chosen generically so that no eigenvector has
a zero entry. To see this, note that $\det(\diag(x_i)-H)$ is irreducible
over $\R$.
Indeed it is affine in each variable, so a factorization would
partition the variables into two nonempty sets. Comparing the
coefficients obtained by omitting $x_i,x_j$ from the leading
monomial, first separately and then together, gives $H_{ij}^2=0$
across the partition. This contradicts connectedness.
Now adjoin a variable $s$ and substitute $x_i=s-d_i$. This invertible
change gives an irreducible characteristic polynomial for
$H+\diag(d_i)$. It is therefore relatively prime over $\R(d_i)$
to each characteristic polynomial obtained by deleting a row and
the corresponding column. Clearing denominators in the B\'ezout
identities gives disjoint spectra outside the zero set of a nonzero
polynomial in the $d_i$. A zero coordinate of an eigenvector
would give a common eigenvalue. This proves the kernel condition.

\subsection{The metric}
Relabel the vertices of this component so that the $A_1$ ideals come
first, and let $r$ be their number. In the $j$-th such compact ideal
complete $T_j$ to an
oriented $b$-orthonormal basis $(T_j,X_j,Y_j)$ with
\[
 [T_j,X_j]=Y_j/\sqrt2
\]
and its cyclic permutations. The factor $1/\sqrt2$ follows from
\eqref{eq:isotropy}. Write $J:\R^r\to\ttt$ for the inclusion
$Je_j=T_j$, and use the real coordinates $(x,y)\in\R^r\oplus\R^r$
along the $X_j,Y_j$. When $r=0$ we simply omit these coordinates.

On $\kk$ take the same two blocks as in \eqref{eq:ansatz}. Thus the
metric is $u^2I$ on $\ttt$ and $I+u^2 C$ on $V$. Use
\eqref{eq:explicit} for $C$ within each simple ideal of rank at least
two and put all other entries of $C$ equal to zero. On $V$ define a
diagonal operator $K$. Set
\[
 L=\sqrt{2/\tau},\qquad \nu=\tau(1-\tau)/2,\qquad
 0<2\nu<\tau ,
\]
and take
\begin{equation}\label{eq:generalK}
 K_{\alpha\alpha}=\frac{1+\delta_\alpha}{|\Pi\alpha|^2},
 \qquad
 \delta_\alpha=
 \begin{cases}
   1/8 &\text{on an ideal of rank at least two},\\
   -\nu/2 &\text{on an }A_1\text{ ideal}.
 \end{cases}
\end{equation}
Make $\kk\perp\ii\kk$. On the imaginary copy write a vector as
$\ii(z+v)$, with $z\in\ttt$ and $v\in V$. Start with the squared norm
\[
 u|z|^2+\langle Pz,z\rangle+\langle(I+uK)v,v\rangle .
\]
In an $A_1$ ideal this still has the rotational symmetry generated by
$T_j$. To break it we tilt the coordinate $z_j=\langle z,T_j\rangle$
towards $x_j$. Let $\zeta$ be obtained from $z$ by replacing just
these $r$ coordinates by
\[
 \zeta_j=\frac{z_j+Lu^2 x_j}{\sqrt{1+L^2u^4}},\qquad 1\le j\le r .
\]
Set $\omega_j=|\Pi T_j|^2>0$ and
$F=\diag_{j\le r}\big(1-(1-p_j)/\omega_j\big)$. The final squared norm is
\begin{equation}\label{eq:tilt}
 u|z|^2+\langle P\zeta,\zeta\rangle+\langle(I+uK)v,v\rangle
 +2Lu^3\langle FJ^*z,x\rangle+\nu u^2(|y|^2-|x|^2).
\end{equation}
In the limit of the rescaled Ricci tensor, the tilt of size $Lu^2$
cancels the positive toral contribution when $p_j=\tau$. The term
involving $\nu u^2$ then makes this direction strictly negative,
while the $O(u^3)$ term cancels a mixed entry.
The initial imaginary block is bounded below by $uI$ for small
$u>0$. Its perturbation is $O(u^2)$ in the fixed Euclidean frame,
so the new block remains positive definite.

Only $\langle P\zeta,\zeta\rangle$ pairs different ideals.
In higher rank, choose the torus to contain the unit dual vector of
$\xi_j$ and take it as $T_j$, identifying the two copies by $\ii$.
In type $A_1$, the tilted covector $\zeta_j$ has unit norm with
respect to $b$. After choosing $u$, rotate the oriented basis so that
$\zeta_j=\xi_j/\|\xi_j\|$. These rotations preserve the bracket and
hence the sign of the Ricci tensor. By \eqref{eq:graphP}, multiplying
the metric by $\rho/\tau$ now gives exactly \eqref{eq:linepair} on each
nonsingleton component. We check the Ricci sign before these rotations
and rescalings.

\subsection{The limit of the Ricci tensor}\label{sec:limit}
Use $R(X,Y)=[\nabla_X,\nabla_Y]-\nabla_{[X,Y]}$ for the curvature.
For a unimodular metric Lie algebra, with real Killing form $B$ and
a real orthonormal basis $(E_i)$, the formula is \cite[\S7.G]{Besse}
\begin{equation}\label{eq:ric}
 \Ric_g(X,X)=
 \underbrace{-\tfrac12 B(X,X)-\tfrac12\sum_i\|[X,E_i]\|_g^2}
 _{-\|S_g(\ad_X)\|_{\rm HS}^2}
 +\tfrac14\sum_{i,j}g([E_i,E_j],X)^2 .
\end{equation}
Here $S_g$ is the symmetric part. We call the two sums the input
and output sums. In our setting $B|_{\kk}=-2b$ and
$B|_{\ii\kk}=2b$ under the identification by $\ii$. Conjugation
relative to $\kk$ is an isometric automorphism, so the compact and
imaginary copies are Ricci-orthogonal.

We evaluate the Ricci tensor on $u^{-2}A$ in place of $A\in\ttt$
and leave all other vectors unchanged. This preserves its inertia.
We describe the limiting form first. Let $V_h$ be the sum of the
$V_j$ from higher-rank ideals. On the roots of each such ideal set
\begin{equation}\label{eq:E}
 E_{\alpha\alpha}=\tfrac12(1-2d_\alpha+\langle P\alpha,\alpha\rangle-\tfrac14),
 \qquad W=\tfrac14\one\one^* ,
\end{equation}
where $E$ is diagonal and $\one$ is the column of ones. Use their
direct sums on $V_h$. On the $A_1$ ideals write
\[
 D_\pm=\diag_{j\le r}(p_j/4\pm\nu/2),\qquad D_->0 .
\]

\begin{proposition}\label{prop:strict}
As $u\downarrow0$, the rescaled Ricci tensor tends on $\kk$ to the
orthogonal direct sum of the following blocks.
\begin{enumerate}[label=\textup{(\roman*)}]
\item On $\ttt_j$ of rank at least two its value at $A$ is
\[
 \tfrac12|A|^2-\tfrac1{16}
 \sum_{\substack{\alpha,\beta\in\Delta_j\\\alpha\ne\beta}}
 \frac{(\alpha(A)-\beta(A))^2}{|\alpha-\beta|^4}.
\]
\item On $V_h$ the limit is $-E-W$.
\item On each compact $A_1$ ideal, in the order $T_j,X_j,Y_j$, the
limit is
\[
 \diag\big(1/2-L^2p_j/4-\nu^2,-(D_-)_{jj},-(D_-)_{jj}\big).
\]
\end{enumerate}
On $\ii V_h$ the limit is $-E$. The remaining imaginary block in
the order $(z,x,y)$ is
\begin{equation}\label{eq:tiltlimit}
 \begin{pmatrix}
 -2I+P^2/2 & LPJ/4&0\\
 LJ^*P/4 & -D_+-\nu I &0\\
 0&0&-D_-
 \end{pmatrix}.
\end{equation}
There are no further mixed terms.
\end{proposition}

These limits imply strict negativity. Lemma~\ref{lem:projection}
bounds the first block by $-I/16$ and gives $E\ge I/24$.
Also $W\ge0$ and $L^2p_j\ge2$. Since
$D_++\nu I\ge \tau(4-3\tau)I/4$, the Schur complement
after eliminating $x$ in \eqref{eq:tiltlimit} satisfies
\[
 -2I+P^2/2+\tfrac{L^2}{16}PJ(D_++\nu I)^{-1}J^*P
 \ \le\ -2I+\frac12\left(\tau^2+\frac1{4-3\tau}\right)(P/\tau)^2
 \ <\ 0
\]
by \eqref{eq:propertynorm}. Thus $g_u$ has $\Ric_{g_u}<0$ for all
sufficiently small $u>0$.

\begin{proof}[Proof of Proposition~\ref{prop:strict}]
We separate the terms that involve the tilt in \eqref{eq:tilt}.
Let $S$ be the metric operator on the imaginary copy and set
$S_0=\diag(P+uI,I+uK)$. The difference $S-S_0$ vanishes on
$\ii V_h$. On $(z,x,y)$ we have
\begin{equation}\label{eq:smallR}
 \frac{S-S_0}{u^2}=
 \begin{pmatrix}
  0&L(PJ+uJF)&0\\
  L(J^*P+uFJ^*)&-\nu I&0\\
  0&0&\nu I
 \end{pmatrix}
 +O(u^2).
\end{equation}
Since $u(P+uI)^{-1}\to\Pi$,
\begin{equation}\label{eq:tiltinv}
 (P+uI)^{-1}(PJ+uJF)\longrightarrow
 U=J+\Pi J(F-I),\qquad PU=PJ,\qquad
 (J^*U)_{jj}=p_j .
\end{equation}
In particular $S^{-1}-S_0^{-1}=O(u^2)$. Indeed, the $zz$-error
$O(u^4)$ meets at most two factors of order $u^{-1}$, while the
$zx$-error meets only one, which is controlled by \eqref{eq:tiltinv}.
Equivalently, both $S_0^{-1}(S-S_0)$ and
$S_0^{-1}(S-S_0)S_0^{-1}$ are $O(u^2)$.

\smallskip\noindent\emph{Root directions before the tilt.}
First replace $S$ by $S_0$. Write $V_+=V$, $V_-=\ii V$ and
$S_+=I+u^2 C$, $S_-=I+uK$. On $V_s$, $s=\pm1$, the Killing term
is $sI$. To evaluate the sums we distinguish toral inputs, toral
outputs and brackets involving only root directions.

For a unit $X$ on the real root plane of $\pm\alpha$ and a
$b$-orthonormal basis $(e)$ of $V$,
\[
 \sum_e|[X,e]_V|^2=1-2d_\alpha .
\]
Indeed the sum over $\kk$ with the full bracket equals one by the
definition of $b$. The toral inputs contribute $d_\alpha$ and so
do the toral outputs since $b([X,Y],Z)$ is alternating. These
quadratic forms are torus-invariant and hence diagonal on the root
planes. As both root metrics tend to $I$, the two choices of root
input in the negative sum of \eqref{eq:ric} contribute
$-(1-2d_\alpha)$ for root outputs. The two ordered choices of
root blocks in the positive sum contribute $(1-2d_\alpha)/2$.
Among toral outputs in the negative sum, only the imaginary copy
has a nonzero limiting cost, contributing
$-\langle P\alpha,\alpha\rangle/2$. Altogether the limit from
these terms is
\[
 -\tfrac12(1-2d_\alpha+\langle P\alpha,\alpha\rangle).
\]

For a toral input, use a $b$-orthonormal eigenbasis of $P$.
The two sums in \eqref{eq:ric} together contribute
\begin{equation}\label{eq:sing}
 \frac{S_s J_A R^{-1}J_A^* S_s-J_A^*RJ_A}{2h},
 \qquad(h,R)=
 \begin{cases}
 (u^2,S_s)&\text{for }A,\\
 (u+\langle PA,A\rangle,S_{-s})&\text{for }\ii A .
 \end{cases}
\end{equation}
Here $h$ is the squared length of the input. In the positive sum the
other input is contracted with $R^{-1}$ and both orders occur.
In the negative sum the output is measured by $R$.

For $\ii A$ the limit vanishes unless $A\in\ker P$. In the latter
case $h=u$. Since $K$ commutes with $J_A$, the numerator equals
$-2suK(-J_A^2)+O(u^2)$. Summing $-J_A^2$ over the kernel gives
$\diag_\alpha|\Pi\alpha|^2$. This explains the denominator in
\eqref{eq:generalK}. The imaginary toral inputs and the Killing
term together now give $-s\delta_\alpha$.

For compact toral inputs the numerator vanishes on $V_-$.
On $V_+$ expand $S_+^{-1}=I-u^2C+O(u^4)$. The limit is
\begin{align*}
 \tfrac12\sum_A(-C J_A^2-J_A^2 C+2J_A C J_A)
 &=\big(\tfrac12|\alpha-\beta|^2 C_{\alpha\beta}\big)_{\alpha,\beta}.
\end{align*}
It equals $I/4-W$ on $V_h$ and zero elsewhere. Adding the
contributions gives $-E-W$ and $-E$ in higher rank.
On the $j$-th $A_1$ plane the toral output contributes $-p_j/4$,
since $d_\alpha=1/2$. The compact and imaginary root blocks in
the $x$ and $y$ coordinates are therefore $-D_-$ and $-D_+$,
respectively, before the tilt.

\smallskip\noindent\emph{The imaginary torus and the effect of the tilt.}
With $S_0$ the action of $\ii A$ on the two root copies is
$\left(\begin{smallmatrix}0&-J_A\\J_A&0\end{smallmatrix}\right)$.
It is symmetric in the limit with squared norm $2|A|^2$.
The two orders of $[V,\ii V]$ give an output term tending to
$|PA|^2/2$. The mixed terms between $\ii A$ and $\ii V$ tend to
zero. Indeed in the symmetric-part term only the compression to
the root spaces enters, and in the output sum only root inputs can
have toral output. The limits are torus-invariant pairings with a
space having no zero weight.

Now restore $S$. Among the entries considered so far, only compact
toral inputs can change the limit. To see this, extend $\Pi$ by zero
on $\ii V$ and write $S_0^{-1}=u^{-1}\Pi+O(1)$ on $\ii\kk$.
In the output sum any term with two singular projections vanishes
because $\ii\ker P$ is abelian. Away from compact toral inputs,
each $O(u^2)$ perturbation of the metric or its inverse therefore
meets at most one factor of order $u^{-1}$, giving an $O(u)$ error.
For compact toral inputs in the imaginary block use \eqref{eq:sing} on all of
$\ii\kk$, extending $J_A$ by zero on the torus. Write
$R_0=\lim(S-S_0)/u^2$. Since $S_0J_A=J_A S_0$ and the action is
zero on the singular block, the correction in $(z,x,y)$ is
\[
 \tfrac12\sum_A(-R_0J_A^2-J_A^2 R_0+2J_A R_0J_A)
 =\begin{pmatrix}
 0&LPJ/4&0\\ LJ^*P/4&-\nu I&0\\ 0&0&\nu I
 \end{pmatrix}.
\]
Here $J_{T_j}$ rotates the $j$-th plane with speed $1/\sqrt2$.
Adding this matrix gives \eqref{eq:tiltlimit}.

\smallskip\noindent\emph{The rescaled compact torus.}
For $A\in\ttt$, the output term evaluated at $u^{-2}A$ tends to
$|A|^2/2$. Indeed $u^{-2}$ cancels the factor $u^2$ in its metric
dual, and each root copy contributes
$\|J_A\|_{\rm HS}^2/4=|A|^2/4$. The inverse mixed entries with the
imaginary torus are $O(u^2)$ and do not contribute. In a higher-rank
ideal the only nonzero symmetric part of $\ad_{u^{-2}A}$ is on $V_j$,
where it is
\[
 \frac{1}{2u^2}S_+^{-1}[S_+,J_A]\ \longrightarrow\
 \tfrac12[C,J_A].
\]
The squared norm of the limit is the sum in part \textup{(i)} with
coefficient $1/16$ by \eqref{eq:explicit}. The mixed entries with
$V$ tend to zero. For the first two terms of \eqref{eq:ric} the
compression of $\ad_X$ to $V$ for $X\in V$ becomes skew in the
limit. For the output sum we again have a torus-invariant pairing.

For an $A_1$ ideal put $E_j=e_je_j^t$ on $\R^r$. The symmetric part
$B_j$ of $\ad_{u^{-2}T_j}$ vanishes on $\kk$. On the imaginary copy
\eqref{eq:smallR} and \eqref{eq:tiltinv} give
\[
 B_j=\frac{1}{2u^2}S^{-1}[S,J_{T_j}]
 \ \longrightarrow\ \frac1{2\sqrt2}
 \begin{pmatrix}
 0&0&-LU E_j\\
 0&0&2\nu E_j\\
 -LE_j J^*P&2\nu E_j&0
 \end{pmatrix}.
\]
Thus $\tr(B_j^2)\to L^2p_j/4+\nu^2$
by $PU=PJ$. Distinct toral axes have zero limiting pairing.
For a compact vector $X$ the first two terms of \eqref{eq:ric}
pair with $u^{-2}T_j$ as $-\tr(B_j\ad_X)$. The only possible
mixed entry with a root vector is at $X=X_j$, and its limit is
\[
 \tfrac L4\big(p_j-(J^*U)_{jj}\big)=0 .
\]
This is the cancellation for which $F$ was chosen. The two brackets
with output in the $T_j$ direction have inputs $X_j,Y_j$ or their
imaginary copies. They contribute no limiting cross term.
Subtracting $L^2p_j/4+\nu^2$ from the output contribution $1/2$
gives the claimed limit.
\end{proof}

\begin{proof}[Reduction of Theorems~\ref{thm:main} and~\ref{thm:graph}
to the rank-one obstruction]
The construction gives the asserted metrics on each connected
component. On an orthogonal sum of commuting ideals the Ricci tensor
is the sum of the intrinsic Ricci tensors by \eqref{eq:ric}. Thus
the construction works on the entire algebra. Conversely, an
isolated $A_1$ vertex gives an orthogonal summand isomorphic to
$\sla$. Proposition~\ref{prop:obstruction} below gives a positive
direction in that summand, even if no assumption is made on the
other ideals. This also treats a single group of complex rank one.
\end{proof}

\begin{proof}[Proof of the second assertion of Corollary~\ref{cor:product}]
We can work on the $r$ ideals isomorphic to $\sla$ and use
\eqref{eq:ansatz} on the others. For $r=0$ there is nothing to add.
For $1\le r\le3$, take these ideals together, including one
higher-rank ideal if $r=1$. Use $P=\tau vv^t$ with $v$ the sum
of the chosen $T_j$. Then $p_j=\tau$, $\Pi T_j\ne0$ and
$\|P/\tau\|_{\rm op}\le3$, so \eqref{eq:propertynorm} holds for small
$\tau$. Omitting $\tau\langle v,\zeta\rangle^2$ in \eqref{eq:tilt}
leaves a positive definite product metric for small $u$.

For $r\ge4$ we use two squares with different roles. The first
gives every $p_j$ a positive lower bound. The second breaks all
$r$ rotational symmetries at once. Its coefficient on the torus
will be small, to keep the mixed Ricci entries small.

Identify the torus with $\R^r$, let $\mathbf e$ be the column of ones
and put
\[
 v=\mathbf e/\sqrt r,\qquad w=(e_1-e_2)/\sqrt2,\qquad
 P=vv^t+r^{-2}ww^t,\qquad B=2r w\mathbf e^t,\qquad Q=PB .
\]
Then $p_j\ge1/r$ and $\omega_j=|\Pi e_j|^2\ge1/2-1/r>0$.
Keep the compact metric and take $\delta_\alpha=0$ in
\eqref{eq:generalK}. On the imaginary copy use the squared norm
\[
 u|z|^2+\langle (I+uK)(x,y),(x,y)\rangle
       +2u^3\langle Fz,x\rangle +\langle P(z+u^2 Bx),z+u^2 Bx\rangle ,
 \qquad F_{jj}=\frac{Q_{jj}-B_{jj}}{\omega_j}
\]
with $F$ diagonal. The first three terms give a positive definite
product metric for small $u$, and the last term is the sum of two squares,
\[
       \langle v,z\rangle^2+
         \big(r^{-1}\langle w,z\rangle+2u^2\langle\mathbf e,x\rangle\big)^2 .
\]

Here are the changes in the calculation of
Proposition~\ref{prop:strict}. In \eqref{eq:smallR} the $zx$ block
is now $Q+uF$ and $\nu=0$. In \eqref{eq:tiltinv} we have
\[
 (P+uI)^{-1}(Q+uF)\longrightarrow U'=B+\Pi(F-B),\qquad
 PU'=Q,\quad U'_{jj}=Q_{jj}.
\]
Thus in the formula for $B_j$ replace $LU$ by $U'$ and $LPJ$
by $Q$. The mixed compact entry vanishes by equality of the
diagonals. Since $Q^tU'=B^tPB=4\mathbf e\mathbf e^t$, we have
$\tr(B_j^2)\to (Q^tU')_{jj}/4=1$ and each rescaled toral
entry tends to $-1/2$. Distinct toral entries still pair to zero
because $E_iE_j=0$ for $i\ne j$. All root diagonal blocks now
tend to $-D/4$ for $D=\diag(p_j)$, and the only remaining mixed
block is $Q/4$ in place of $LPJ/4$ in \eqref{eq:tiltlimit}.
The Schur complement on the imaginary torus is bounded by
\[
 -2I+P^2/2+QD^{-1}Q^t/4\le -3I/2+ww^t<0,
\]
since $Q=2w\mathbf e^t/r$ and $D\ge I/r$. This proves the assertion.
\end{proof}

\subsection{The extension to quasi-split real algebras}\label{sec:quasi}

We prove Theorem~\ref{thm:quasi}. In the complex construction the
two tori $\ttt$ and $\ii\ttt$ had the same dimension. What mattered
was their action on the root spaces. The first torus acted by
rotations within each copy and the second interchanged the copies.
For a quasi-split algebra the spaces $\mathfrak m$ and $\mathfrak a$
play these two roles. We write out the changes, in particular the
estimate for the rotations when their frequencies repeat.

\smallskip\noindent\emph{The two actions.}
Let $\theta$ be the Cartan involution and use
$b(X,Y)=-B(X,\theta Y)/2$ on the real algebra. This agrees on both
copies of a complex ideal with our earlier choice of $b$.
The subalgebra $\mathfrak m\oplus\mathfrak a$ is its own centralizer
and consists of commuting semisimple elements. Its complexification
is a Cartan subalgebra. Choose a regular $H\in\mathfrak a$ to define
the positive roots. This is possible because no root vanishes on
$\mathfrak a$. Write a positive root as
\[
 \alpha(T+A)=\ii\lambda_\alpha(T)+\gamma_\alpha(A),\quad
 T\in\mathfrak m,\quad A\in\mathfrak a,\quad \gamma_\alpha(H)>0 .
\]
Use the dual norms of $b$. With unit root vectors $e_\alpha$ for
the Hermitian extension of $b$, put
\[
 v_\alpha=(e_\alpha+\theta e_\alpha)/\sqrt2,\qquad
 w_\alpha=(e_\alpha-\theta e_\alpha)/\sqrt2 .
\]
The $v_\alpha$ and $w_\alpha$ give orthonormal bases of the
complexifications of $V_+=\kk\ominus\mathfrak m$ and
$V_-=\mathfrak p\ominus\mathfrak a$, respectively. Indeed $\theta$
interchanges the positive and negative root spaces, and
$\ad_T,\ad_A$ are skew-adjoint and self-adjoint, respectively.
In both bases $\ad_T$ has entries $\ii\lambda_\alpha(T)$, while
$\ad_A$ exchanges $v_\alpha,w_\alpha$ with coefficient
$\gamma_\alpha(A)$. Complex conjugation relative to $\mathfrak l$
pairs $(\lambda,\gamma)$ with $(-\lambda,\gamma)$, and we choose the
root vectors accordingly.
In particular
\begin{equation}\label{eq:twoactions}
 \sum_{\alpha>0}\lambda_\alpha(T)^2=|T|^2,\qquad
 \sum_{\alpha>0}\gamma_\alpha(A)^2=|A|^2 .
\end{equation}
Both follow by tracing the squares on the two copies.

\smallskip\noindent\emph{A zero frequency.}
For ideals that are complex simple algebras viewed as real, keep the
construction of
Proposition~\ref{prop:strict}. On every other simple ideal the
complexification is simple. Indeed, complex conjugation relative to
$\mathfrak l$ acts transitively on its simple summands; if it
interchanged two of them, the fixed algebra would be a complex simple
algebra viewed as real. That alternative is excluded by the choice of
ideal, so conjugation fixes each summand.
When this complexification has rank at least two,
\begin{equation}\label{eq:qsd}
 d_\alpha'=|\lambda_\alpha|^2+|\gamma_\alpha|^2\le2/3 .
\end{equation}
Apply Lemma~\ref{lem:projection} to the compact real form
$\kk\oplus\ii\mathfrak p$ with torus
$\mathfrak m\oplus\ii\mathfrak a$. Its negative Killing form is
twice our reference inner product, accounting for the factor two.
In rank one there is just one positive root. Then
$\mathfrak m=0$ and $d_\alpha'=1$ by \eqref{eq:twoactions}.
For a unit $A\in\mathfrak a$ with $\gamma_\alpha(A)=1$,
the real vectors $v_\alpha,A,-w_\alpha$ have the brackets
of $T,X,Y$ in the six-dimensional example, by invariance of $B$.
Thus this ideal is $\mathfrak{sl}_2(\R)$.

If $\mathfrak m\ne0$ on an ideal with simple complexification, some
positive root has $\lambda_\alpha=0$. In fact complex conjugation
relative to $\mathfrak l$ preserves the positive system and fixes its
unique highest root
\cite[Chs.~II, V]{Knapp}. From the basis $(v_\alpha)$ of $(V_+)_\C$,
choose one vector of frequency zero and one for each distinct nonzero
frequency, taking conjugate vectors for opposite frequencies. On these
vectors use the matrix $C$ in \eqref{eq:explicit} with frequencies in
place of roots, setting
$C=0$ on the rest. If $\mathfrak m=0$ set $C=0$ throughout.

To see why a single zero frequency suffices, let $m_\lambda$ be the
multiplicity of a nonzero frequency. By \eqref{eq:twoactions},
$2m_\lambda|\lambda|^2\le1$. In the ordered sum of
\eqref{eq:rootdiff} keep just the pairs involving a zero frequency and
the pairs of opposite frequencies. Their contribution is
\[
 \sum_{\lambda\ne0}\frac{9\lambda(T)^2}{4|\lambda|^4}
 \ \ge\ 9\sum_{\lambda\ne0}m_\lambda\lambda(T)^2=9|T|^2 ,
\]
where both sums use distinct frequencies. This is exactly the
bound needed on the rescaled compact torus.

\smallskip\noindent\emph{The metric and its Ricci tensor.}
For strict negativity, work on a connected component in which every
vertex of type $\mathfrak{sl}_2(\R)$ or $\sla$ has a neighbor.
We treat isolated vertices of these two types separately below.
Choose one unit axis in $\mathfrak a$ per ideal and set $\tau=1/2$.
If the component has at least two vertices, use \eqref{eq:graphP}
with negative edge coefficients. Then $p_j=\tau$ at every vertex,
so \eqref{eq:propertyP} holds with the lower bound on $p_j$ imposed
for both exceptional types. For a single nonexceptional vertex,
take $P=0$. Keep the earlier formulas on complex ideals, identifying
$\ii\ttt$ with the corresponding part of $\mathfrak a$.
Only the $\sla$ ideals require a tilt.

For each remaining ideal take $u^2I$ on $\mathfrak m$ and $I+u^2C$
on $V_+$. The metric on $\mathfrak a$ is the common block $uI+P$
with the indicated tilts, and on $V_-$ take $I+uK$ with
\[
 K_{\alpha\alpha}=\frac{1+\delta_\alpha}{|\Pi\gamma_\alpha|^2},
 \qquad
 \delta_\alpha=
 \begin{cases}
  0 &\text{on }\mathfrak{sl}_2(\R),\\
  1/8 &\text{otherwise}.
 \end{cases}
\]
These operators are real because the conjugate labels have the
same $\gamma_\alpha$. The denominator is nonzero by
\eqref{eq:propertyP}. The Cartan involution is an isometry.

Here is the limit on the new root directions. For $X=v_\alpha$ or
$w_\alpha$ and a real $b$-orthonormal basis $(E_i)$, we have
$\sum_i\|[X,E_i]\|_b^2=-B(\theta\bar X,X)=2$, since
$\ad_X^*=-\ad_{\theta\bar X}$ for the Hermitian extension of $b$.
The inputs from
$\mathfrak m\oplus\mathfrak a$ account for $d_\alpha'$ and the
outputs there account for the same amount. For the latter equality
use invariance of $B$, which makes the bracket coefficients
alternating up to signs in a basis adapted to $\theta$. These
identities hold as diagonal Hermitian forms by the two actions
above. Thus the brackets involving only root directions contribute
$-(2-2d_\alpha')/4$ and the surviving toral output in the input
sum contributes $-\langle P\gamma_\alpha,\gamma_\alpha\rangle/2$.
The $\mathfrak a$ inputs exchange the two spaces. In
\eqref{eq:sing} the two maps between them now have the same
coefficient $\gamma_\alpha(A)$, so the limit on $V_s$ from these
inputs is $-sK_{\alpha\alpha}|\Pi\gamma_\alpha|^2$.
Adding the Killing term gives $-s\delta_\alpha$. The only further
term is on $V_+$, where the compact rotations add
$(I-\one\one^*)/4$ on the chosen vectors.

On an ideal whose complexification is simple of rank at least two,
\eqref{eq:qsd} bounds both limiting root blocks above by $-I/24$.
For a vertex of type $\mathfrak{sl}_2(\R)$ in the component under
consideration, $d_\alpha'=1$, $\delta_\alpha=0$ and $C=0$.
Both entries are $-p_j/2\le-\tau/2<0$.
On a single split simple algebra of rank at least two the prescription reduces to
\[
 \begin{array}{c|ccc}
   &\kk&\mathfrak a&V_-\\ \hline
   g_u&I&uI&\diag_{\alpha>0}\big(1+9u/(8|\gamma_\alpha|^2)\big).
 \end{array}
\]

Finally, let $T$ lie in the compact torus of an ideal with simple
complexification. By \eqref{eq:twoactions} the output term at $u^{-2}T$
tends to $|T|^2/2$, while the symmetric part of the adjoint action
contributes $-\|[C,\ad_T]\|_F^2/4$ in the limit. The zero-frequency
estimate makes their sum strictly negative for $T\ne0$.
On $\mathfrak a$ the symmetric action gives $-2I$ and the output gives $P^2/2$ by
\eqref{eq:twoactions}. No mixed torus--root entry on the new
ideals survives. On the compact side the limiting symmetric
part $[C,\ad_T]/2$ pairs to zero with the skew root compression
of a compact adjoint action. On the noncompact side, the action
of $A$ is diagonal on the original root lines $\C e_\alpha$ of
both signs. In the limit we may use these lines in the contraction
because both root metrics tend to $I$. A root vector has zero
diagonal there, by addition of roots. In the output sums a
toral component requires opposite roots, whose bracket has no
root component. The only mixed terms from the tilt are those in
\eqref{eq:tiltlimit}, since the other ideals commute with the tilted
root planes. The same Schur complement proves strict negativity.

It remains to consider isolated exceptional vertices. An isolated
ideal is an orthogonal summand, so its Ricci tensor is intrinsic
by \eqref{eq:ric}. For $\mathfrak{sl}_2(\R)$, Milnor
\cite[\S4]{Milnor} rules out strict negativity. The diagonal
metric $(1,1,2)$ in the basis of one factor of the six-dimensional
example has Ricci tensor $\diag(0,-2,0)$ and hence realizes
nonpositivity. For $\sla$, Proposition~\ref{prop:obstruction}
rules out even nonpositivity. Taking orthogonal sums over the
components proves Theorem~\ref{thm:quasi}.\qed

\subsection{Attaching the exceptional factor to another Lie group}\label{sec:attach}

The pairing in the example on $\sLC\times\sLC$ also works when
the other Lie group has no complex structure. Under the condition
$\chi(Z)=0$ below, the correction to the first Ricci block is the
sum of a commutator and a nonnegative quadratic form. We retain
the commutator and make the quadratic form vanish.

\begin{corollary}\label{cor:attach}
Let $H$ be a Lie group with a left-invariant metric $h$ of negative Ricci curvature. Define $Z$ by
$h(Z,u)=\tr(\ad_u)$ for $u\in\mathfrak h$. Suppose some nonzero
$\chi\in\mathfrak h^*$ satisfies
\[
 \chi([\mathfrak h,\mathfrak h])=0,\qquad \chi(Z)=0 .
\]
Then both $\sLC\times H$ and $\pLC\times H$ admit left-invariant
metrics of negative Ricci curvature with a rank-one pairing of
the two summands. The induced quotient metric on $H$ can be taken
to be $h$. The hypothesis on $\chi$ holds whenever
$\dim(\mathfrak h/[\mathfrak h,\mathfrak h])\ge2$.
\end{corollary}
\begin{proof}
Put $\mathfrak a=\sla$, viewed as a real Lie algebra. First consider any metric on
$\mathfrak a\oplus\mathfrak h$ with restriction $g$ to
$\mathfrak a$ and with a rank-one pairing. The orthogonal complement
of $\mathfrak a$ is a graph
$\tilde u=u+\chi(u)X$ for some $X\in\mathfrak a$.
Use the quotient metric $h$ and normalize $|\chi|_h=1$.
At this stage we impose no condition on $\chi$. Write $D=\ad_X$
on $\mathfrak a$. The brackets are
\[
 [\tilde u,Y]=\chi(u)DY,\qquad
 [\tilde u,\tilde v]=\widetilde{[u,v]}-\chi([u,v])X
 \quad (Y\in\mathfrak a).
\]
In the general Ricci formula \cite[\S7.G]{Besse} the additional
term in \eqref{eq:ric} is $-S(\ad_{\tilde Z})$. Indeed unimodularity
of $\mathfrak a$ makes $\tilde Z$ the metric dual of the trace of
the adjoint action.
Using an $h$-orthonormal basis $(e_i)$, the first Ricci block is
\begin{equation}\label{eq:comm}
 \Ric_g+\tfrac12[D,D^*]-\chi(Z)S(D)
 +\tfrac14\sum_{i,j}\chi([e_i,e_j])^2\,g(X,\cdot)^{\otimes2}.
\end{equation}
We identify forms and operators by the block metrics. Indeed the
mixed brackets add $-D^*D/2$ to the input sum and $DD^*/2$ to the
output sum. The last term comes from the two graph inputs.

Apply \eqref{eq:comm} to the example in Section~\ref{sec:intro}
with $\mathfrak h=\sla$, viewed as a real Lie algebra. Then $Z=0$, and dropping the last term
shows that the resulting $g,X$ satisfy
$\Ric_g+[D,D^*]/2<0$.

Keep $g,X$ and now use the given $H,h,\chi$, with $\chi$ normalized.
Take quotient metric $\varepsilon^2h$ and graph
$\tilde u=u+\varepsilon\chi(u)X$. In the orthonormal frame
$\varepsilon^{-1}\tilde e_i$ the two conditions on $\chi$ make
the last two terms in \eqref{eq:comm} vanish. In this frame the
second block and the mixed entries are
\[
 \varepsilon^{-2}\Ric_h-\|S(D)\|^2_{\rm HS}\chi\otimes\chi,
 \qquad
 \Ric(Y,\varepsilon^{-1}\tilde e_i)
   =-\chi(e_i)\langle S(\ad_Y),S(D)\rangle_{\rm HS}.
\]
Indeed each bracket now takes values in a single block, so the
output sum has no mixed entries. The symmetric parts give the
displayed corrections. The second block is negative definite with
inverse $O(\varepsilon^2)$, while the mixed block stays bounded.
Thus the Schur complement remains negative definite for small
$\varepsilon>0$.
Multiplying the metric by $\varepsilon^{-2}$ restores $h$ on the
quotient and gives the pairing $-\varepsilon^{-1}g(X,Y)\chi(u)$.
The last assertion follows by taking a nonzero functional
on the abelianization annihilating the image of $Z$.
\end{proof}

For example, let $H=H_1\times H_2$, where each $H_i$ is nonunimodular
and admits a left-invariant metric of negative Ricci curvature.
We show that each $\mathfrak h_i$ is nonunimodular, even if $H_i$
is disconnected. Suppose to the contrary that $\mathfrak h_i$ is
unimodular for some $i$. For any abelian ideal $V$ of $\mathfrak h_i$,
taking the trace of \eqref{eq:ric} over $V$ gives
\[
 \tr_V\Ric=\tfrac14\sum_{j,k}\|\operatorname{pr}_V[E_j,E_k]\|^2\ge0,
\]
where $(E_j)$ is an orthonormal basis of $V^\perp$. Indeed, for
$X\in V$ we have $\ad_X^2=0$, and the two orders of the mixed
brackets in the output sum cancel the input sum. Strict negativity
therefore excludes every nonzero abelian ideal. The last nonzero
term of the derived series of any nonzero solvable ideal would be
such an ideal, so $\mathfrak h_i$ would be semisimple. Every
$\operatorname{Ad}(a)$, $a\in H_i$, would then preserve its
nondegenerate Killing form and have determinant of absolute value
one, contradicting nonunimodularity of $H_i$.
The two nonzero trace functionals vanish on commutators and are
supported on different factors. They are therefore linearly
independent on the abelianization of $\mathfrak h$.

\section{A positive Ricci direction on \texorpdfstring{$\sLC$}{SL(2,C)}}\label{sec:normal}

\begin{proposition}\label{prop:obstruction}
For each real inner product $g$ on $\sla$ there is a nonzero vector
$v$ with $\Ric_g(v,v)>0$.
\end{proposition}

Our aim is to rule out $\Ric_g\le0$ without assuming any compatibility
between the metric and the complex structure. We first write the metric
and the bracket in two convenient frames. Subsection~\ref{sec:deduction}
then gives the proof using the estimates that follow.

All matrices are of order three unless specified
otherwise. The symbols $t,*,\bar{\phantom A}$ as superscripts or
accents denote transpose, conjugate transpose and complex
conjugation, respectively. The cofactor matrix $\cof S$ has
transpose $\adj S$. Its polarization is
\[
 F(S,T)=\cof(S+T)-\cof S-\cof T .
\]

\subsection{Two unitary frames}\label{sec:frames}
Let $E=E_{12}$, $F_0=E_{21}$ and $H_0=\diag(1,-1)$.
In the basis $\ii(E+F_0)/2,(F_0-E)/2,\ii H_0/2$ the bracket is the
complex bilinear cross product. In any complex frame we thus have
\[
 [z,w]=A(z\times w),\qquad
 A_{\rm new}=(\det U)U^{-1} A_{\rm old}U^{-t}
 \quad(z_{\rm old}=Uz),
\]
since $(Uz)\times(Uw)=(\det U)U^{-t}(z\times w)$.
In particular $A$ is symmetric and invertible.

With $Jz=\ii z$ and $\mathcal C z=\bar z$, use a unitary frame for
$g_H=(g+g(J\,\cdot,J\,\cdot))/2$. Relative to this real Euclidean
metric, $g$ has operator $G=I+W\mathcal C$ with $W^t=W$ and
$\|W\|_{\rm op}<1$. Indeed $G-I$ is real self-adjoint and
anticommutes with $J$. For any symmetric complex matrix $S$,
the real self-adjoint operator $S\mathcal C$ has eigenspaces for
opposite eigenvalues paired by $J$. Choose a real orthonormal basis
in each positive eigenspace and a unitary basis of the kernel.
Together these vectors form the columns of a unitary matrix $V$
with $S=V\diag(\sigma_i)V^t$, $\sigma_i\ge0$.
For $S=W$ the eigenvalues of $G$ are $1\pm\sigma_i$.
Their positivity gives the asserted norm bound. Under unitary
change of frame $W$ goes to $U^*W\bar U$. We will alternate
between two choices.
\begin{itemize}
\item In the \emph{metric frame},
$W=\diag(q_1,q_2,q_3)$, $1>q_1\ge q_2\ge q_3\ge0$.
\item In the \emph{bracket frame}, $A=\diag(c,1,b)$ with
$c\ge1\ge b>0$. In fact for $A=V\diag(\sigma_i)V^t$ with
decreasing singular values take $U=\overline{\det V}\,V$
so that the determinant factor cancels the phase in the change
of bracket. This also changes $W$ by the rule above. Dividing the
bracket by $\sigma_2$ then multiplies the Ricci tensor by
$\sigma_2^{-2}$.
\end{itemize}
Set
\[
 P=I-W\bar W,\quad D=P^{-1},\quad d=\det P,\qquad
 (p,s,u)=(1-q_1^2,1-q_2^2,1-q_3^2).
\]
Thus $0<p\le s\le u\le1$ are the eigenvalues of $P$.

The two frames serve different purposes. The metric frame has three
orthogonal pairs of axes, but every entry of $A$ may contribute to the
curvature; we use this frame to show $p+s>u$. In the bracket frame the
three real axes span a compact real form, so a single weighted trace on
this subspace tests all three at once. The eigenvalues $p,s,u$ are
unchanged by the switch of frames and connect the two estimates.

\smallskip\noindent\emph{The Hermitian case.}
If $W=0$, the six vectors $e_i,\ii e_i$ in the bracket frame are
orthonormal. For the first real axis, the Killing term and the input
and output sums in \eqref{eq:ric} give, in that order,
\[
 \Ric_g(e_1,e_1)=2b-(1+b^2)+c^2=c^2-(1-b)^2>0 .
\]
Here the output comes from $[e_2,e_3]=ce_1$ and
$[\ii e_2,\ii e_3]=-ce_1$ and their reversals. When $W\ne0$, the same
six vectors need no longer be orthogonal. We now keep all their
pairings.

\subsection{A square in the Hermitian part}
Put $M=A\bar A$, $N=\tr M$, $n=\tr(PM)$, $C=\cof A$, $Y=DW$.
Write the operator of the Ricci tensor relative to $g_H$ as
$H+K\mathcal C$, with $H^*=H$, $K^t=K$. In any of the unitary frames,
\eqref{eq:ric} gives
\begin{equation}\label{mp:ric}
 H+K\mathcal C=G[A(\cof D)\bar A+A(\cof Y)A\mathcal C]G
 -F(\bar D,\bar M)+[2\bar C+F(\bar Y,\bar A W\bar A)]\mathcal C .
\end{equation}

We derive the formula by separating the Killing term and the two
bracket sums. Put $L_z w=z\times w$ and let $V$ have as columns a real
$g$-orthonormal basis $(v_i)$, written in complex coordinates. From
$G^{-1}=D-Y\mathcal C$ and
$G^{-1}z=\sum_i v_i\re(v_i^*z)$ we obtain
$VV^*=2D$, $VV^t=-2Y$.
The identity $x^tF(S,T)y=\tr(T^t L_x S L_y^t)$ follows by
expanding the cross product. In particular
$\tr_\C(\ad_z^2)=-2z^t C z$. The input sum
$\frac12\sum_i\|[z,v_i]\|_g^2$ is
\[
 \tr(\bar M L_zD L_z^*)-\re\tr(A\bar W A L_z Y L_z^t)
 =z^* F(\bar D,\bar M)z-\re\big[z^t F(Y,A\bar W A)z\big] .
\]
For $h_{ij}=v_i\times v_j$, the minor multiplication formula gives
$\sum_{i<j}h_{ij}h_{ij}^*=4\cof D$ and
$\sum_{i<j}h_{ij}h_{ij}^t=4\cof Y$.
With $\eta=\bar A Gz$ we have
$g(z,[v_i,v_j])=\re(\eta^*h_{ij})$.
Using $2(\re w)^2=|w|^2+\re(w^2)$, the last term in
\eqref{eq:ric} is
$\eta^*(\cof D)\eta+\re[\eta^*(\cof Y)\bar\eta]$.
These three computations prove \eqref{mp:ric}.

Averaging over $z$ and $\ii z$ removes the antilinear part. We
complete a square in the remaining part so that nonpositivity
will bound the size of each row of a single matrix.
Write $H_d=dH$, $K_d=dK$, $X=W\bar A+A\cof W$. Then
\begin{equation}\label{mp:sq}
 \begin{aligned}
 H_d&=XPX^*-dK_0,\\
 K_0&=(nP-PMP)/d-(\tr D-1)M+A\bar D\bar A .
 \end{aligned}
\end{equation}
Indeed $d F(\bar D,\bar M)=nP-PMP$. The two identities
\[
 \bar P\cof W=(\cof W)P,\qquad
 \bar P-(\cof W)P(\overline{\cof W})
     =d[(\tr D-1)I-\bar D]
\]
are immediate in the metric frame and transform covariantly.
Substitution into the complex linear part of \eqref{mp:ric}
gives the square. 

In the bracket frame write $a_i=A_{ii}$, $m_i=a_i^2$ and
$K_i=(K_0)_{ii}$. Expanding the minors gives
\begin{equation}\label{mp:K}
 K_i=m_i+\sum_{j\ne i}(m_j-m_i)D_{kk},\qquad
 (K_0)_{ij}=a_i a_j\bar D_{ij}-m_kD_{ij}\quad(i\ne j),
\end{equation}
where $k$ is the index other than $i,j$. In particular
$\sum K_i=N$. 

\subsection{Deduction of the rank-one obstruction}\label{sec:deduction}
In the bracket frame $A=\diag(c,1,b)$, so $c\ge1\ge b>0$. Here and
through Section~\ref{sec:finish}, our standing assumption is
\[
 \Ric_g(v,v)\le0 \qquad (\forall v\in\sla) .
\]
We now have $2v^*Hv=\Ric_g(v,v)+\Ric_g(\ii v,\ii v)\le0$ for
\emph{all} $v$. This allows us to use \eqref{mp:sq} as a matrix
inequality,
\[
 0\le XPX^*\le dK_0,\qquad
 \|e_i^*XP^{1/2}\|^2\le dK_i .
\]
The first estimate controls correlations between rows, while
the second isolates a single axis. We first return to the metric
frame to constrain the spectrum of $P$. From
Section~\ref{sec:slope} onward we use the bracket frame.

We compare the extreme singular values of $A$ with the extreme
eigenvalues of $P$. We measure the excess of $c^2$ over one in units of $p$, and
the deficit of $b^2$ in units of $u$. Thus
\[
 T=(c^2-1)/p,\qquad \ell=(1-b^2)/u .
\]
The root data from Section~\ref{sec:roots} play no further role. A
\hyperref[sec:notation]{notation index} with page references appears on
page~\pageref{sec:notation}.

\begin{proof}[Proof of Proposition~\ref{prop:obstruction} from the estimates below]
We compare two estimates of the same scalar. The key is to retain the
relation between the two error terms in the upper bound.

\smallskip\noindent\emph{Step 1. Control the two spectra.}
In the metric frame, Proposition~\ref{prop:triangle} gives $u-s<p$. In
the bracket frame, Lemma~\ref{lem:slope} uses this gap to bound $c^2-1$
by $5b^2p/4$. The smaller $p$ is, the closer the two larger bracket
singular values must be. The remaining discrepancy is measured by
$\beta=1-b^2$. The diagonal inequality \eqref{mp:tbound} gives
$\beta\le u$.

\smallskip\noindent\emph{Step 2. Test two positive weights.}
The first weight tests the three real axes of the bracket frame. It
measures
\[
 m_{01}=4\tr(C\adj P)-\tr(PM)\tr P
\]
against the relative position of the two frames.
Proposition~\ref{prop:trace} gives an upper bound and
Lemma~\ref{lem:spectral} a spectral lower bound. If $b$ is small,
the latter need not be positive. To handle that possibility, the
second weight uses the cofactor matrix of $A$. It distinguishes the
third axis and gives $\beta<2/3$ in Proposition~\ref{prop:betabound}.

\smallskip\noindent\emph{Step 3. Compare the bounds.}
Set $a=b^2$ and $x=p/u$. The first weight gives two errors, one
involving $\im P$ and one involving $WA-AW$. The principal minors
of $K_0$ control them together. Inequality~\eqref{eq:tracebound}
records the gain from using these minors only once.
Proposition~\ref{prop:ularge} gives $u>1/2$, so
\eqref{mp:xbound} gives $x<1/8$. Lemma~\ref{lem:envelope} then
bounds $x$ in terms of $u,\ell$ alone. Substitution leaves one
comparison on a planar domain. Proposition~\ref{prop:comparison}
and Lemma~\ref{lem:boundarypositive} give incompatible signs,
\[
 0\ge\mathcal R(u,\ell)>0,\qquad
 1/2\le u\le1,\quad 0\le\ell\le1,\quad u\ell\le2/3 .
\]
This contradiction proves the existence of a positive direction.
\end{proof}

\section{A triangle inequality in the metric frame}\label{sec:triangle}
\begin{proposition}\label{prop:triangle}
If $\Ric_g\le0$, then $p+s>u$.
\end{proposition}

In other words, as $p$ tends to zero the remaining two eigenvalues
must come together, with $u-s<p$. We prove this by considering
the shortest and longest axes in each complex coordinate line. The
key is to use a single constraint on the eigenvalues of a real
symmetric matrix $Y$, namely a lower bound for $(\tr Y)^2/\tr(Y^2)$.
This lets us treat all possible signatures of $Y$ together.

Suppose $p+s\le u$ and use the metric frame. Rescale its $i$th
vector by $(1+q_i)^{-1/2}$. The metric becomes $\diag(I,D)$,
where, locally in this section,
\[
 D=\diag(t,b,r)=\diag(d_i),\qquad
 d_i=\frac{1-q_i}{1+q_i},\qquad 0<t\le b\le r\le1 .
\]
Write the new bracket matrix as $X+\ii Y$, with $X,Y$ real symmetric.
Let $R_0,R_1$ be the restrictions of $2\Ric$ to the real and
imaginary three-spaces. Write $U=D^{-1}$ and
$\mathcal J(T)=(\tr T)I-T$. Equation~\eqref{eq:ric} gives
\begin{align*}
 R_0&=Q+E+M-4\cof Y-\mathcal J(Y D Y),\\
 Q&=X(\cof U)X,\qquad
 E=2X^2-(\tr X^2)I+4\cof X-F(U,X D X),\\
 M&=Y\mathcal J(U)Y-F(U,Y^2),\qquad \tr M=0,\\
 R_1&=D\big[X\mathcal J(U)X+Y(I+\cof U)Y\big]D\\
    &\quad-\mathcal J(X D X+Y^2)-F(U,X^2+Y D Y)-4\cof X+4\cof Y .
\end{align*}
In fact the brackets of two real, one real and one imaginary,
and two imaginary inputs have coefficient pairs
$(X,Y),(-Y,X),(-X,-Y)$, respectively. Thus mixed inputs give
the output terms $Y\mathcal J(U)Y$ and $DX\mathcal J(U)XD$.

\subsection{The gap between the lengths}
Set $q=\sqrt{tb}$, $T=t+b$, $\sigma=q^2+rT$, $Q_0=\tr Q$.
In terms of $D$, the eigenvalues $p,s,u$ are the numbers
$4d_i/(1+d_i)^2$. The assumption $p+s\le u$ gives $t,b<r$ and, by
comparison of denominators, $T<r$.
Clearing denominators yields
\[
 (r-T)(1-rT)\ge[L+(1+r^2)T-rq^2]q^2,\qquad L=4+6r+4r^2 .
\]
Put
\[
 x=t/r,\quad y=b/r,\quad S=x+y,\quad H=(1-S)/(xy) .
\]
Thus $r-T=Hq^2/r$. Divide by $q^2/r$ and use $xy\le S^2/4$ to obtain
\begin{equation}\label{eq:Hlower}
 H\ge\max\left\{\frac{4(1-S)}{S^2},\
 h_r(S):=\frac{rL+r^2(1+r^2)S-r^4 S^2/4}{1-r^2S}\right\}.
\end{equation}
The bounds decrease and increase, respectively, in $S$. They coincide
when $t=b$ and $p=s=u/2$. Solving for $S=2z$ gives
\begin{equation}\label{eq:Hzero}
 \frac1z=1+r+r^2+(1+r)\sqrt{1+r^2},\qquad
 H\ge H_0=(1+r)^2(r+\sqrt{1+r^2})^2-1 .
\end{equation}
Also $q\le rz$, since $2q/r\le S=1-H(q/r)^2$.
As $4rz/(1+rz)^2=u/2\le1/2$, we have $q\le3-2\sqrt2$.
We shall also use
\begin{equation}\label{mp:triH}
 H\ge H_0\ge h_0:=r(4+7r+7r^2+4r^3).
\end{equation}
Indeed, expanding \eqref{eq:Hzero} reduces this to
$2(1+r)^2\ge(1+2r)(1+\sqrt{1+r^2})$, which follows from
$\sqrt{1+r^2}\le1+r^2/2$ for $r\le1$.

\subsection{A bound on the trace of the imaginary part}
Write $R_X=Q+E$ and $R_Y=R_0-R_X$. We claim
\[
 R_X\ge-k_1 Q_0 I,\qquad \tr R_X\ge(1-k_0)Q_0,\qquad
 k_1=\sigma+2rq,\quad k_0=\sigma+2\sqrt2 rq .
\]
The first estimate bounds the possible negative contribution of $X$
on an eigenvector of $Y$. The second will eliminate $Q_0$ via
$\tr R_X\le-\tr R_Y$. To prove them, expand $U$ and $XDX$ into
rank-one terms. The cross product gives
$F(U,XDX)\ge0$. Moreover,
\[
 \tr X^2+\tr F(U,XDX)\le \sigma Q_0,\qquad
 4\|\cof X\|_{\rm op}\le2rq Q_0.
\]
In the first inequality the diagonal coefficients agree and the
off-diagonal comparison uses
$4+(d_i+d_j)/d_k\le(d_i+d_j)^2/(d_i d_j)+(d_i+d_j)/d_k$.
For the second write $X=Z\diag(\sqrt{br},\sqrt{tr},\sqrt{tb})$.
The two largest singular values of $Z$ have product at most
$\tr(ZZ^t)/2=Q_0/2$.
To bound $4\tr\cof X$, put $b_i=d_jd_k$ for distinct $i,j,k$.
The diagonal variables $z_i=X_{ii}/\sqrt{b_i}$ give
$4\sum_{i<j}\sqrt{b_i b_j}\,z_i z_j$. At most two terms are
negative, and they share an index. Since $\sqrt{b_i b_j}\le rq$
and $2|z_1|(|z_2|+|z_3|)\le\sqrt2\sum z_i^2$, this part is at
least $-2\sqrt2 rq\sum z_i^2$. Each term $-4X_{ij}^2$ has
corresponding coefficient $1/b_i+1/b_j\ge2/(rq)$ in $Q_0$.
This proves the claim.

\begin{lemma}\label{tri:trace}
If $r\le3/5$, then
\[
  (\tr Y)^2\ge\gamma\tr(Y^2),\qquad \gamma=3-(5r/2)^2.
\]
\end{lemma}
\begin{proof}
We first show $k_1\le K(1-k_0)$, where $K=9r^2/4$. With
$v=q/r$ we have $\sigma=r^2-(H-1)q^2$, so we need
\[
  (1+K)[1-(H-1)v^2]+2(1+\sqrt2 K)v\le9/4 .
\]
For $r\le2/5$, replace $H$ by $rL$, a lower bound.
The left side increases up to $v=1/(2+2r)\ge z$, since $rL-1<2$.
There, on replacing $\sqrt2$ by $3/2$, the difference from $9/4$,
multiplied by $4(1+r)^2/r$, is at least
$10+11r-15K/r>0$.
For $2/5\le r\le3/5$, maximize the quadratic on the whole line.
It suffices that
\[
 P_1(r)=(h_0-1)(1+K)(5/4-K)-(1+10K/7)^2>0 .
\]
The coefficients of $r^2,r^3,r^4$ are positive and those of
$r^5,\ldots,r^8$ are negative. Thus $P_1''(r)/r^3$ decreases.
Since $P_1''(2/5)<0$ and $P_1(2/5),P_1(3/5)>0$, concavity proves the claim.

Assume $Y\ne0$. Divide both $X$ and $Y$ by an eigenvalue of $Y$ of
largest absolute value. The eigenvalues of $Y$ are now $1,\mu,\nu$
with $|\mu|,|\nu|\le1$. In this eigenbasis the value of $M$ on the
first unit eigenvector is
$(1-\mu^2)U_{33}+(1-\nu^2)U_{22}$.
Since $U\ge r^{-1}I$, $D\le r I$, testing $R_0$ on
this vector and then taking its trace gives
\[
 \frac{2-\mu^2-\nu^2}{r}-4\mu\nu-r(\mu^2+\nu^2)
 \le k_1Q_0\le-K\tr R_Y
 \le 2K\big[(\tr Y)^2-(1-r)\tr(Y^2)\big].
\]
Set $w=1/\sqrt{\tr(Y^2)}$ and $\xi=w\tr Y$.
Since $k_1Q_0\ge0$, we have $\xi^2\ge1-r\ge2/5$. Also
$w\ge1/\sqrt3$, so Cauchy--Schwarz gives
$\xi\ge w-\sqrt{2(1-w^2)}\ge-1/\sqrt3$. Thus $\xi>0$.
Dividing the preceding inequality by $2\tr(Y^2)$ gives
\begin{equation}\label{tri:phi}
 \Phi(w,\xi):=2w\xi+\frac{3/r+r-4}{2}w^2
 +1-\frac{r+1/r}{2}+K(1-r)-(1+K)\xi^2\le0 .
\end{equation}

For fixed $\xi$ the smallest possible $w$ is attained when two
eigenvalues coincide. Indeed $(1-\mu)(1-\nu)\ge0$ reads
$6w^2-4w\xi+\xi^2-1\ge0$. Its smaller root is at most
$\xi/3\le1/\sqrt3$. At the larger root the eigenvalues are
$1,1,z$, where
\[
 \xi=(2+z)/\sqrt{2+z^2},\qquad -1\le z\le1 .
\]
Such a $z$ exists since the quotient increases from $1/\sqrt3$
to $\sqrt3$. As $\Phi$ is increasing in $w$, the same inequality
\eqref{tri:phi} must hold for this triple. In the original variables
it says
\[
 F(z)=1-z^2-4rz-r^2(1+z^2)-2rK[2+4z+r(2+z^2)]\le0 .
\]
This concave quadratic is positive at $-1$ and at $1-5r/2$.
To check the latter put $J(r)=F(1-5r/2)/r$, with $J(0)=1$.
On $[0,2/5]$ the quadratic $J'''$ is concave and positive at
both ends, so $J'$ is convex. Since $J'(2/5)<0$, the minimum
of $J$ is at an endpoint, and $J(2/5)>0$. On $[2/5,3/5]$ we
have $J^{(4)}<0$, so $J''$ is concave and exceeds $20$ by its
endpoint values. Now $40J(1/2)>J'(1/2)^2$, so the quadratic
lower bound at $1/2$ is positive. Hence $z>1-5r/2$ and
\[
 3-\xi^2=\frac{2(1-z)^2}{2+z^2}<(5r/2)^2 .
\]
\end{proof}

\subsection{A test on four axes}
Consider the sum
\begin{equation}\label{mp:tax}
 \mathcal B=(R_1)_{33}+r\big[(1+b)(R_0)_{11}
       +(1+t)(R_0)_{22}+r\tr R_0\big]=\mathcal B_X+\mathcal B_Y\le0 .
\end{equation}
The first term tests the longest imaginary axis. The weights on the
real axes make the first two diagonal coefficients differ by a
multiple of $x-y$ in each of the two quadratic forms.
Set
\[
 C=2(1-r^2),\quad F_x=2r(1+r+rx),\quad B=H-(1+2r)r^2-r(2+r^2S).
\]
For $r\le3/5$ take $\lambda=(C-2r)/\gamma>0$ and otherwise
take $\lambda=0$. By Lemma~\ref{tri:trace} it suffices to show
that the two forms
\[
 \mathcal B_X,\qquad \mathcal B_Y-\lambda\big[(\tr Y)^2-\gamma\tr(Y^2)\big]
\]
are positive definite. We chose $\lambda$ so that when $r\le3/5$
the first two diagonal variables of $Y$ enter one square together.

\smallskip\noindent\emph{Off-diagonal entries.}
These occur only as squares. The coefficients of
$X_{12}^2,X_{23}^2$ from \eqref{mp:tax} are
\[
\begin{aligned}
 &4-2T+r^2 g(t,b,r)+b(1/t-t)+t(1/b-b),\\
 &(r-b)/q^2+r(r-b)/t-8r(1+b)+r^2 g(b,r,t)+r(1/b-b),
\end{aligned}
\]
where $g(i,j,k)=(1/i+1/j-i-j)/k-8$.
They are positive because $1/t+1/b\ge2/q>11$ and, using
$r-b=t+Hq^2/r$,
\[
 g(b,r,t)\ge (r-b)(1+1/(br))/t-8\ge H/r^2-7>0,\qquad
 (r-b)/q^2+r(r-b)/t>1/r+L+r\ge16r .
\]
The coefficients of $Y_{12}^2,Y_{13}^2$ in $\mathcal B_Y$ are
\[
\begin{aligned}
 P_{12}&=S[H-(1+2r)r^2]+(1+r)(b-t)^2/q^2+2r(1-q^2)-2C,\\
 P_{13}&=3r-2+r^2(4-2r)+ry/x-rx[1-2r+2r^2+r^2(1+S)] .
\end{aligned}
\]
Interchanging $t,b$ and $x,y$ gives the remaining coefficients.
Since $SH\ge2(\sqrt{1+H_0}-1)\ge4r+3r^2$, $q\le r/2$ and
$x,S<1$, we get
\[
 P_{12}>6r+6r^2-\tfrac52 r^3-4,\qquad
 P_{13}>2(1-r)(3r^2-1).
\]
These lower bounds are nonnegative for $r\ge3/5$. For $r\le3/5$
the trace correction adds $2C-4r$ to each, giving
$r(4+4r-5r^2)/2>0$ and $2(1-r+r^2-3r^3)>0$.

\smallskip\noindent\emph{Diagonal entries of $X$.}
Their matrix is
\[
 \begin{pmatrix}1+\sigma+xD_3&-C&F_x\\-C&1+\sigma+yD_3&F_y\\
 F_x&F_y&D_3\end{pmatrix},
 \qquad D_3=r\left[\frac{r(1-\sigma)}{q^2}-2-2r-T\right].
\]
We claim $D_3>8r(1+r)$ and $k=qD_3/r\ge2$. Put $V=1/z$ from
\eqref{eq:Hzero}. Since $\sigma=r^2-(H-1)q^2$, $H_0=V^2-2V$,
$T<r$ and $q\le r/V$, we have
\[
 \frac{D_3}{r}\ge\frac{r(1-r^2)}{q^2}+rH_0-2-4r
 \ge \frac{V^2}r-2rV-2-4r .
\]
For the first claim, expand $V^2-2r^2V$ and use
$\sqrt{1+r^2}\ge1+2r^2/5$. This gives
\[
 V^2-2r^2V-10r-12r^2\ge
 4-2r-7r^2+2r^3+\tfrac45r^2(1+r)^2\ge\tfrac15 .
\]
The polynomial decreases on $[0,1]$ since its derivative is convex
and negative at both ends.

For $r\le3/5$, the bound $r(1-r^2)/q+(rH_0-2-4r)q$ for $k$
decreases up to $q=r/V$ since $r^2<1/2$. Hence
$k\ge V-2r^2-(2+4r)r/V\ge2$ by $V\ge2+2r+3r^2/2$.
For $r\ge3/5$, clearing denominators in $p+s\le1$ gives
$1-T+q^2\ge4q$, so $1/q+q\ge6$ and $(1-rT)/q\ge6-2r-q$.
Consequently $k=r(1-rT)/q-(2+3r+T)q\ge r(6-2r)-(2+5r)q>2$,
using $q\le3-2\sqrt2<7/40$.

Take the Schur complement of $D_3$. For the first two variables
$v_1,v_2$ put $f=2r(1+r)$ and $\kappa=(f+r^2 S)/D_3$.
Cauchy--Schwarz gives
\[
 \frac{(F_xv_1+F_yv_2)^2}{D_3}\le
 \kappa\big[f(v_1+v_2)^2+4r^2(xv_1^2+yv_2^2)\big].
\]
Hence the quadratic form of the Schur complement is bounded below by
\[
 (1+\sigma-\kappa f)(v_1^2+v_2^2)
 +(D_3-4r^2\kappa)(xv_1^2+yv_2^2)-2(C+\kappa f)v_1v_2 .
\]
The coefficients of the first two terms are positive. Indeed,
$D_3>4f\ge f^2$ and $r^2S\le\sigma$ give $\kappa f<1+\sigma/4$,
while $r^2S\le f/4$ gives $\kappa<5/16$.
Thus the bound is positive on either coordinate axis away from zero.
For $v_1v_2\ne0$, use $v_1^2+v_2^2\ge2|v_1v_2|$ and
$xv_1^2+yv_2^2\ge2(q/r)|v_1v_2|$. Since $k=qD_3/r$, it suffices
that $1+\sigma-C+k>2\kappa(f+2rq)$.
This follows from $1-C+k\ge1+2r^2>11r/4$ and
\[
 2\kappa(f+2rq)\le \frac{r(3+2r)(3+r+2q)}{4(1+r)}
 \le \frac{11r}{4}\qquad(q<1/5).
\]

\smallskip\noindent\emph{Diagonal entries of $Y$.}
Write $v_i=Y_{ii}$. Put $h=2r+r^2+3r^3$, $b_0=h_0-h$, $e=\lambda(\gamma-1)$ and
$f=2r(1+r)+\lambda$. The first two diagonal coefficients are
$r(1+S+q^2)+e+xB$ and the same with $y$ in place of $x$.
The third is $B+e$. Thus $B\ge H-h\ge b_0$ gives the lower bound
\[
 \begin{pmatrix}
 r(1+S)+e+(H-h)x&C-\lambda&-f-2r^2x\\
 C-\lambda&r(1+S)+e+(H-h)y&-f-2r^2y\\
 -f-2r^2x&-f-2r^2y&b_0+e
 \end{pmatrix}.
\]

For $r\le3/5$ our choice of $\lambda$ gives
$w:=C-\lambda=2r+e>0$. Indeed $\gamma w=C(\gamma-1)+2r$
and $\gamma\ge1$ for $r\le1/2$, $\gamma\ge3/4$ otherwise.
Also $H-h\ge rH$, since $[(1-r)h_0-h]/r$ is concave and
positive at both endpoints. Using $1-S=Hxy$, the first entry
is at least
\[
 w+(H-h)x-rHxy\ge w+b_0x(1-y)\ge w+b_0x^2.
\]
Hence the first two variables contribute at least
$w(v_1+v_2)^2+b_0[(xv_1)^2+(yv_2)^2]$. Completing these three
squares against $v_3$, it suffices to prove
\[
 b_0+e>f^2/w+8r^4/b_0 .
\]
Since $b_0\ge8r^2$, replace the last term by $r^2$. Direct expansion gives
\[
 P_2(r):=\frac{\gamma}{r^2}\big[(b_0+e-r^2)w-f^2\big]
 =\frac4{r^2}-25+10r+\tfrac{33}2r^2-8r^3-\tfrac72r^4+50r^5+50r^6.
\]
Here $P_2''>300$ by $24/r^4+1500r^4\ge360$. Since $P_2(1/2)=5/4$
and $P_2'(1/2)=-81/4$, the quadratic lower bound at $1/2$ is positive.

For $r>3/5$ no trace correction is needed. Take the Schur
complement of $b_0$. Its first diagonal entry is at least
\[
 A+Hx/2,\qquad A=r(S-1/3).
\]
Indeed $3r(1+r)^2\le b_0\le4r(1+r)^2$, so $r\le f^2/b_0\le4r/3$
and $(f+r^2)/b_0\le1/2$. Use
$(f+2r^2x)^2\le f^2+4r^2x(f+r^2)$ and $h+2r^2\le h_0/2$.
The other diagonal entry is bounded similarly. The off-diagonal
entry lies between $C-(f+r^2)^2/b_0$ and $C-f^2/b_0$, since $S\le1$.
Its absolute value is at most $25r/16$. For the upper bound use
$C\le9r/4$, and for the lower one use
\[
 (C+25r/16)b_0-(f+r^2)^2
 =r(1-r)(64r^4+78r^3+132r^2+121r+32)/8.
\]
Finally $V_0=AS+(1-S)/2\ge1/2-(1/2+r/3)^2/(4r)>5/18$.
Both diagonal entries are at least $V_0/S>0$, since $x,y\ge xy/S$.
Their product is at least
\[
 (A+Hx/2)(A+Hy/2)=A^2+HV_0/2>5r^2/2>(25r/16)^2,
\]
using $H\ge h_0\ge18r^2$ by \eqref{mp:triH}.
This proves positive definiteness in both cases.

Since $X+\ii Y$ is invertible, at least one of the two positive
definite forms has positive value. This contradicts \eqref{mp:tax}
and proves Proposition~\ref{prop:triangle}.\qed

\section{The two largest bracket singular values}\label{sec:slope}
Return to the bracket frame $A=\diag(c,1,b)$ and write
\[
 a=b^2,\quad \beta=1-a,\quad t=c^2-1,\qquad
 x=p/u,\quad y=s/u,\quad T=t/p,\quad \ell=\beta/u .
\]
By \eqref{mp:K} the two leading diagonal entries of $K_0$ are
\begin{equation}\label{mp:k12}
 K_1=1-(\beta+t)D_{22}-t(D_{33}-1)\ge0,\qquad
 K_2=1+tD_{33}-\beta D_{11}\ge0 .
\end{equation}
In particular $D\ge I/u$ gives
\begin{equation}\label{mp:tbound}
 \beta\le u,\qquad t\le(u-\beta)/(2-u)\le a,\qquad
 tD_{33}\le a.
\end{equation}
The square in \eqref{mp:sq} improves the scale of this bound from
$u$ to $p$. This matters when only one eigenvalue of $P$ is small.

\begin{lemma}\label{lem:slope}
If $H_{11}\le0$ then $t\le2ap$. If also $p+s\ge u$, then
\[
 t\le\min\left\{1+x,\frac{1+\sqrt2}{2}\right\}ap<\frac54 ap .
\]
\end{lemma}
\begin{proof}
Put $v=A\bar W e_1$, $w=\overline{\cof W}\,e_1$ and $k=ps$.
Then $X^*e_1=v+cw$ and $\|v\|^2\ge a(1-P_{11})$.
If $s=1$, then $u=1$, $\rank W\le1$, $w=0$ and $d=p$.
Since $P\ge pI$, the first diagonal entry of \eqref{mp:sq} gives
$K_1\ge\|v\|^2$. Using $p(D_{22}+D_{33}-1)=P_{11}$ and
$D_{22}\ge1$ in \eqref{mp:k12}, we obtain
\[
 a(1-P_{11})\le K_1
 =1-\beta D_{22}-tP_{11}/p\le a-tP_{11}/p .
\]
As $P_{11}>0$, this gives $t\le ap$.

Suppose $s<1$. We have $P> kI$. Completing a square in $v$ gives
\begin{equation}\label{mp:resolvent}
 uK_1\ \ge\ k^{-1}\|P^{1/2}(v+cw)\|^2
 \ \ge\ a(1-P_{11})-(1+t)\Xi,\qquad
 \Xi=w^*P(P-kI)^{-1}w.
\end{equation}
The square discarded before division by $k$ is
$\|(P-kI)^{1/2}v+c(P-kI)^{-1/2}Pw\|^2$.

Take $W=U\diag(\sqrt{1-p_i})U^t$, where $(p_1,p_2,p_3)=(p,s,u)$,
and put $r=|U_{13}|^2$. The point of taking $k=ps$ is that the
two smaller eigenvalues contribute the same coefficient to $\Xi$.
Indeed, with $j,l$ complementary to $i$, the cofactor formula gives
\[
 \Xi=\sum_i |U_{1i}|^2
       \frac{p_i(1-p_j)(1-p_l)}{p_i-ps}
     =1-u+rE,\qquad E=\frac{(u-p)(u-s)}{u-ps}.
\]
Since $|U_{23}|^2\le1-r$, we have
$u(D_{22}-1)\ge1-u+r(u-s)/s\ge\Xi$.
Use this to absorb the term $\beta\Xi$ in \eqref{mp:resolvent},
writing $1+t=a+t+\beta$. This yields
\[
 t\,[u(D_{22}+D_{33})-1-rE]\le a(P_{11}+rE).
\]
The bracket on the left is $u(P_{11}-rE)/(ps)$, as is seen by
expanding $D_{22}+D_{33}=\tr D-D_{11}$ in the same eigenbasis.
Since $P_{11}\ge ru$,
\[
 \frac{t}{ap}\le y\frac{1+\delta}{1-\delta},\qquad
 \delta=\frac{E}{u}=\frac{(1-x)(1-y)}{1-uxy}\le1-y .
\]
This proves $t\le2ap$. If $x+y\ge1$, then
$\delta\le y(1-y)/(1-y+y^2)$ by first replacing $u$ by one
and then $x$ by $1-y$ (with $\delta=0$ if $y=1$). The resulting
bound $y/(1-2y+2y^2)$ attains its maximum at $y=1/\sqrt2$.
It is also at most $2-y\le 1+x$, since
$(2-y)(1-2y+2y^2)-y=2(1-y)^3$.
\end{proof}

\section{A trace on the compact real form}\label{sec:trace}

Let $R_c=\re(H_d+K_d)$ be the restriction of $d\,\Ric$ to the three real axes of the bracket frame. We use $I_3$ for the identity and write
\[
 \begin{gathered}
 \tau=\tr P,\qquad m_{01}=4\tr(C\adj P)-n\tau,\qquad
 \mathcal Q=2\tr\big((\re D)R_c\big),\\
 V=I_3+W,\qquad Y_V=V\bar D\bar V,\qquad \rho=\lambda_{\max}(Y_V),\\
 \mathcal Q_\rho=\mathcal Q+\tr\big((\rho I_3-Y_V)H_d\big).
 \end{gathered}
\]
Both $R_c$ and $H_d$ are negative semidefinite. Since $\re D>0$ and $\rho I_3-Y_V\ge0$, we have $\mathcal Q_\rho\le\mathcal Q\le0$. Adding the correction removes the inverse matrices and leads to the cancellation in \eqref{mp:pair}.

\subsection{What the trace must control}
We now bound $m_{01}$ by estimating $m_{01}-\mathcal Q_\rho$. A bound in terms of the singular values alone restricts the range of $p/u$. Within that range we also need the relative position of the two frames. Measure it by $I,O\ge0$ defined by
\begin{align*}
 I^2&=\tfrac12\|PA-A\bar P\|_F^2
 =\sum_{i<j}\big[(a_i-a_j)^2|P_{ij}|^2+4a_i a_j(\im P_{ij})^2\big],\\
 O^2&=\tfrac12\|WA-AW\|_F^2=\sum_{i<j}(a_i-a_j)^2|W_{ij}|^2 .
\end{align*}
Write $I^2=I_R^2+I_I^2$ for the contributions of the real
and imaginary parts of $PA-A\bar P$. In particular
$I_I^2=\sum_{i<j}(a_i+a_j)^2(\im P_{ij})^2$.
\begin{proposition}\label{prop:trace}
Put $D_*=(c+1)/2$, $G_*=(c-b)/2$. Then
\begin{equation}\label{mp:triple}
 m_{01}\le m_{01}-\mathcal Q_\rho\le
 \min\{D_*^2/27+G_*^2,\ 2I_I^2+4O(O+I_R)\}.
\end{equation}
For $u\le1/2$ we also have
\begin{equation}\label{mp:imagtrace}
 m_{01}-\mathcal Q_\rho\le 2I_I^2+\min\{7u^2,9/8\}G_*^2 .
\end{equation}
\end{proposition}
To prove the bounds, dilate $I_3+W$ until the largest singular value of the translated matrix reaches one. In symbols, we seek $0<g<1$ such that
\[
 Q=g^{-1}(I_3+W)-I_3,\qquad \|Q\|_{\rm op}=1 .
\]
One of the three
pairs of off-diagonal entries then cancels. The two other pairs
can be estimated either by singular values or by two skew-symmetric
matrices.

\subsection{Removing inverse matrices}
The weight $\re D$ introduces inverse matrices. In the combination $K_d-H_dW$ the rightmost factor $G$ produces a factor $\bar P$, which cancels $\bar D$. Let $R$ be any real diagonal matrix. Equation~\eqref{mp:ric} gives
\begin{equation}\label{mp:ZI}
 \begin{aligned}
 Z(R)&=2\re\tr\big((K_d-H_dW)\bar D R\big)\\
 &=2\re\tr\Big[\big(XPA+(nI_3-PM)W+2C\adj\bar P\big)R
                       +P F(\bar W,R)AWA\Big].
 \end{aligned}
\end{equation}
In fact in the output term the antilinear coefficient before
multiplication by the rightmost $G$, scaled by $d$, is
$A\bar P(\cof W)A+WAPA=XPA$. After multiplication by $G$, forming
the difference above produces the right factor $\bar P$.
For the input term use $W\bar D=DW$. Since $\bar Y,AWA$ are symmetric,
$\tr(F(\bar Y,AWA)\bar D R)=\tr(F(\bar Y,\bar D R)AWA)$,
by the trilinear polarization of the determinant, and
$dF(\bar Y,\bar D R)=P F(\bar W,R)$.
Equation~\eqref{mp:sq} also gives
\begin{equation}\label{mp:trH}
 \mathsf t=-\tr H_d=(\tau-2)n-I^2-2\re\tr\big(P(\cof\bar W)AWA\big).
\end{equation}
Indeed in $dN-\tr(XPX^*)$ the cofactor identities following
\eqref{mp:sq} give, apart from the cross term,
$d\tr((\tr D)M-DM)-2n+\tr(PA\bar P A)$.
Now use $d((\tr D)I_3-D)=\tau P-P^2$.

Since $DW=W\bar D$, taking the trace in the definition of $Z(I_3)$ and using $Y_V=D+\bar D-I_3+Y+\bar Y$ gives the identities
\[
 \mathcal Q=Z(I_3)-\mathsf t+\tr(H_dY_V),\qquad
 \mathcal Q_\rho=Z(I_3)-(1+\rho)\mathsf t=:m_{01}+\mathcal T .
\]
Thus the entire error to estimate is $-\mathcal T$. We have chosen $m_{01}$ to remove the cofactor term involving $C$ in $Z(I_3)$.
Let $J_0(W)=(\tr W)I_3-W$. Take $R=I_3$ in \eqref{mp:ZI} and
use $\cof V=I_3+J_0(W)+\cof W$ to obtain
\begin{align*}
 Z(I_3)-m_{01}
 &=n\tau+2\re\tr P\big[(I_3+J_0(\bar W))AWA+M(\cof W+J_0(W))\big],\\
 Z(I_3)-\mathsf t-m_{01}&=I^2+2\re\tr\big(P(\cof\bar V)AVA\big).
\end{align*}

\subsection{Dilation to the boundary}
Since $\|W\|_{\rm op}<1$, the matrix $V$ is invertible and
$\rho>0$. The same $\rho$ that gave the trace bound now determines
how far to dilate $V$. Put $h=1/(1+\rho)$, $g=1-h$, $Q=(W+hI_3)/g$, $P_0=I_3-Q\bar Q$
and $U=I_3+Q$. The matrices $Y_V$ and
$\bar D^{1/2}\bar V V\bar D^{1/2}$ have the same spectrum.
Complex conjugation therefore gives
\[
 \rho P-V\bar V=g^2P_0/h\ge0,\qquad \det P_0=0,\qquad
 P=g(P_0+hU\bar U).
\]
In particular $\|Q\|_{\rm op}=1$ and $U=V/g$. We use this
boundary matrix only to estimate the trace of the original metric.
All inverse matrices have disappeared from the formulas for
$Z(I_3)$ and $\mathsf t$.
Expand $h\mathcal T=h(Z(I_3)-\mathsf t-m_{01})-g\mathsf t$
using $h\cof V+g\cof W=g^2\cof Q+hgI_3$. This gives
\begin{align*}
 h\mathcal T
 &= I^2+2hg^2\re\tr P(AQA-\bar Q M)+g^3\re\tr(P\mathcal F),\\
 \mathcal F&=(\|Q\|_F^2-1)M+2(\cof\bar Q)AQA .
\end{align*}
Here the coefficient of $n$ is collected by
$2hg^2(1+\re\tr Q)-2gh^2-g(\tau-2)=g^3(\|Q\|_F^2-1)$.
Write $\langle B,L\rangle=\re\tr(BL^*)$. The skew-symmetric matrices
\[
 B_0=PA-A\bar P,\qquad L=P_0A-A\bar P_0,\qquad E=QA-AQ
\]
satisfy $B_0=g^2 L+hg(E+\bar E)$ and
$2\re\tr P(AQA-\bar Q M)=\re\tr(B_0 E)=-\langle B_0,\bar E\rangle$.
Consequently
$gI^2/h-g^2\langle B_0,\bar E\rangle=g^5\|L\|_F^2/(2h)+g^4\langle L,E\rangle$.
It follows that
\begin{equation}\label{mp:T}
 \begin{aligned}
 \mathcal T&=I^2+g^4 X_0/h+g^4(X_1-\tfrac12\|L\|_F^2+\langle L,E\rangle),\\
 X_0&=\tfrac12\|L\|_F^2+\re\tr(P_0\mathcal F),\qquad
 X_1=\re\tr(U\bar U\mathcal F).
 \end{aligned}
\end{equation}

\subsection{Cancellation of one pair}
The dilation has forced one singular value of $Q$ to equal one.
We will see that this makes the contribution from the pair $(2,3)$
cancel in the last parenthesis of \eqref{mp:T}. Take a Takagi
factorization $Q=S q S^t$, $q=\diag(1,\mu,\nu)$.
First assume $1>\mu\ge\nu>0$. Locally put $q_i=q_{ii}$ and
\[
 J=S^*\bar S,\quad \psi=\det J,\quad B=S^*A\bar S,\quad G_1=S^*AS,\quad
 \Delta=\cof q,\quad Y_1=q+J .
\]
Then $J$ is symmetric unitary, $G_1$ is Hermitian,
$B=G_1J=J\bar G_1$ and $U=SY_1 S^t$. For
$L'=S^*L\bar S$ and $E'=S^*E\bar S$ we have
\begin{align*}
 L'&=[I_3-q^2,B],\qquad E'=q\bar G_1-G_1q,\\
 \mathcal F'&=S^*\mathcal F S=(\mu^2+\nu^2)B\bar B+2\psi\Delta\bar B q\bar B .
\end{align*}
Let $j=1-\mu^2$, $\delta=1-\nu^2$. Completing a square and retaining
only its first column yields
\begin{equation}\label{mp:X0}
 X_0=\|(I_3-q^2)^{1/2}(Bq+\psi\Delta\bar B)\|_F^2
 \ge j(1-\nu)^2|B_{12}|^2+\delta(1-\mu)^2|B_{13}|^2.
\end{equation}
Indeed expansion of the squared norm gives the cross term in
$\re\tr(P_0\mathcal F)$. Since
$q_i^2+\Delta_{ii}^2=\mu^2+\nu^2$ for $i=2,3$, the difference
of coefficients of $|B_{ik}|^2$ is $(1-q_i^2)(q_k^2-q_i^2)$.
Combining the $ik,ki$ entries gives $|L'_{ik}|^2$.

For $X_1$ put $D_1=\diag(\mu,1,1)$, $\Pi=e_1e_1^t$, $\eta=\nu^2j$ and
$Z=D_1 q\bar B+\bar\psi D_1^{-1}B\Delta$.
Since $(\mu^2+\nu^2)I_3-D_1^2 q^2=\Delta^2+\eta\Pi$,
\[
 \tfrac12(\mathcal F'+\mathcal F'^*)=
 Z^*Z+B(\Delta^2+\eta\Pi)\bar B-\Delta\bar B D_1^{-2} B\Delta .
\]
Multiply by $Y_1Y_1^*$, take the trace and use
$D_1^{-2}=I_3+\eta\Pi/(\mu\nu)^2$ to obtain
\begin{align*}
 X_1&=\|ZY_1\|_F^2+R_2-R_3,\\
 R_2&=\|(q+\bar J)B\Delta\|_F^2-\|B\Delta(q+J)\|_F^2,\\
 -R_3&=\eta\big(\|(q+\bar J)B e_1\|^2-\|(q+\bar J)\Delta\bar B e_1\|^2/(\mu\nu)^2\big).
\end{align*}
Write $m_{ik}=L'_{ik}$, $e_{ik}=E'_{ik}$, $G_{ik}=(G_1)_{ik}$
and $\Delta_i=\Delta_{ii}$. From
$\bar J B=\bar G_1$, $J\bar B=G_1$, $q_i\Delta_i=\mu\nu$ we find
\begin{align*}
 R_2&=\sum_{i,k}\big[(q_i^2-q_k^2)\Delta_k^2 |B_{ik}|^2+
                2q_i(\Delta_k^2-\Delta_i^2)\re(B_{ik}G_{ik})\big]\\
 &=\sum_{i<k} q_l^2\big[|m_{ik}|^2-2\re(m_{ik}\bar e_{ik})\big],
      \qquad \{i,k,l\}=\{1,2,3\}.
\end{align*}
In the first step the matrices inside the norms are
$(qB+\bar G_1)\Delta$ and $\mu\nu B+B\Delta J$, with
$\|\bar G_1\Delta\|_F=\|B\Delta J\|_F$. The second step uses
$\Delta_k^2-\Delta_i^2=q_l^2(q_i^2-q_k^2)$.
In $-R_3$ divide the second vector by $\mu\nu$ and multiply on
the left by $J$ to get $(G_1+q^{-1}\bar B)e_1$.
Set $r_2=\nu^2/\mu^2$, $r_3=j/\delta$. Then
\begin{align*}
 -R_3&=\eta\sum_{i=2,3}\big[(q_i^2-q_i^{-2})|B_{i1}|^2+
                        2(q_i-q_i^{-1})\re(B_{i1}G_{i1})\big]\\
 &=-\sum_{i=2,3}r_i\big[(1+q_i^2)|m_{1i}|^2-
                    2q_i\re\big(m_{1i}(e_{1i}+q_i\bar e_{1i})\big)\big].
\end{align*}
Here $m_{1i}=-(1-q_i^2)B_{1i}$ and
$e_{1i}+q_i\bar e_{1i}=(1-q_i^2)G_{i1}$.
As $q_1=1$, the pair $23$ in \eqref{mp:T} cancels exactly, leaving
\begin{equation}\label{mp:pair}
 \begin{aligned}
 X_1-\tfrac12\|L\|_F^2+\langle L,E\rangle
   &=\|ZY_1\|_F^2-\sum_{i=2,3}\big(b_i|m_{1i}|^2-2\re(m_{1i}z_i)\big),\\
 b_2&=1+r_2,\qquad b_3=2r_3,\\
 z_2&=\bar e_{12}+(\nu^2/\mu)e_{12},\quad z_3=r_3(\bar e_{13}+\nu e_{13}).
 \end{aligned}
\end{equation}

\subsection{Joint estimates for the skew-symmetric matrices}
Set
\[
 z=g^2\|L\|_F/\sqrt2,\quad w=g^2\delta,\quad
 m=\tfrac12 g^2\left(|z_2|^2+|z_3|^2\right)^{1/2}.
\]
Equations~\eqref{mp:X0}, \eqref{mp:pair} and Cauchy--Schwarz give
\begin{equation}\label{mp:joint}
 \begin{aligned}
 -\mathcal T&\le -I^2+\gamma z^2+4zm,\\
 \gamma&=\max\left(0,1+\nu^2/\mu^2-\frac{(1-\nu)^2}{hj},
                           \frac{2j-(1-\mu)^2/h}{\delta}\right)\le 2 .
 \end{aligned}
\end{equation}
Split $I^2=I_R^2+I_I^2$ according to the real and imaginary parts of
$B_0$ and let $Z_R=g^2\|\re L\|_F/\sqrt2$. Then
\begin{equation}\label{mp:realtwo}
 z^2=I_I^2+Z_R^2,\qquad
 Z_R\le\min\{I_R+2hO,\,2gO,\,wG_*\},\qquad
 m\le\min\{gO,\,wG_*\}.
\end{equation}
The equality and first bound on $Z_R$ follow from
$B_0=g^2L+hg(E+\bar E)$ and $g\|E\|_F=\sqrt2O$.
The second uses $\re L=-\re(Q\bar E+E\bar Q)$ and
$\|Q\|_{\rm op}=1$. For the third write $A$ as $I_3$ plus
$c-1$ times the first axis projection minus $1-b$ times the
third. Since $0\le\re P_0\le\delta I_3$, each column of
$\re P_0-\delta I_3/2$ has length at most $\delta/2$.
The commutator norm of each projection with $\re P_0$, divided
by $\sqrt2$, is therefore at most $\delta/2$.
For $m$ use $|z_i|\le 2|e_{1i}|$, and also
$e_{1i}=\bar G_{1i}-q_iG_{1i}$ to obtain
\[
 |z_2|\le (1+\mu)(1-\nu^2/\mu)|G_{12}|\le 2\delta|G_{12}|,\qquad
 |z_3|=j|G_{13}|\le 2\delta|G_{13}|.
\]
Here $(1-\mu)(1+\nu^2/\mu)\le (1+\mu)(1-\nu^2/\mu)$,
and subtracting $(c+b)I_3/2$ from $G_1$ gives
$|G_{12}|^2+|G_{13}|^2\le G_*^2$.

The mixed term in \eqref{mp:joint} can be absorbed without
putting the same coefficient on both parts of $I^2$. Indeed
$-z^2+4zm\le4m^2$ and $\gamma\le2$ give
\begin{align*}
 -\mathcal T-2I_I^2
 &\le 4m^2+3Z_R^2-I_R^2\\
 &\le (2gO+Z_R)^2-I_R^2
 \le (2O+I_R)^2-I_R^2=4O(O+I_R).
\end{align*}
The second line uses $m\le gO$ and $Z_R\le2gO$, followed by
$Z_R\le I_R+2hO$. This proves the second bound in \eqref{mp:triple}.

The dilation identity $P=g(P_0+hU\bar U)$ implies $g\delta\le u$,
so $w\le gu$. The first line of the preceding estimate is at most
$7w^2G_*^2$. For a second bound, interpolate in $\gamma$ between
$0$ and $2$ in \eqref{mp:joint}. At zero,
$-3z^2+3Z_R^2+4zm\le4w^2G_*^2$.
Indeed, if $z\le wG_*$ use $Z_R\le z$, and if $z\ge wG_*$
use $Z_R\le wG_*$ and maximize the resulting quadratic. Thus
\[
 -\mathcal T-2I_I^2\le(4+3\gamma/2)w^2G_*^2 .
\]
Multiplying the definition of $\gamma$ by $\delta$ gives
\[
 \delta\gamma\le\max_{0\le v\le1}
       \big(2(1-v^2)-(1-v)^2/h\big)=\frac{4h}{1+2h}.
\]
For the two entries use $j\le\delta$ with $v=\nu,\mu$, respectively.
If $u\le1/2$, then $w\le g/2$ and hence
\[
 (4+3\gamma/2)w^2\le g^2+3hg^3\le g^2+3hg
   =1+h-2h^2\le9/8.
\]
This proves \eqref{mp:imagtrace}.

\subsection{The bound in terms of singular values}
We now return to \eqref{mp:pair} and estimate the two surviving
pairs directly. This gives the first bound in \eqref{mp:triple}, which
depends on $c,b$ alone. First observe that
\[
 |B_{12}|^2+|B_{13}|^2\le D_*^2,\qquad |G_{12}|^2+|G_{13}|^2\le G_*^2.
\]
For the first inequality apply a unitary congruence on the last
two coordinates to arrange $B_{13}=0$, $B_{12}=B_{21}\ge0$.
The sum of these two equal entries is bounded by the sum of the
largest two singular values. Indeed for two orthonormal pairs
$(v_i),(w_i)$ expand $\sum_i v_i^* B w_i$ in singular vectors.
Cauchy--Schwarz bounds each coefficient in absolute value by one
and the sum of the absolute values by two. The second inequality
follows by centering $G_1$ as above.

Substitute $-I^2\le-z^2+g^4\delta^2G_*^2$ in \eqref{mp:T}.
Use \eqref{mp:X0}, \eqref{mp:pair} and the bounds for $z_2,z_3$ to get
\begin{align*}
 -\mathcal T&\le g^4\delta^2G_*^2+
       g^4\sum_{i=2,3}\big(F_i|B_{1i}|^2+2 C_i|B_{1i}G_{1i}|\big),\\
 F_2&=j^2(\nu/\mu)^2-j(1-\nu)^2/h,\qquad C_2=j(1+\mu)(1-\nu^2/\mu),\\
 F_3&=\delta[2j-\delta-(1-\mu)^2/h],\qquad C_3=\delta j.
\end{align*}
Set $\lambda=g^4/(1-g^4)$, so
$\alpha=4h\lambda=4g^4/(1+g+g^2+g^3)\le g^2$.
With $2C_i|B_{1i}G_{1i}|\le\lambda C_i^2|B_{1i}|^2+
|G_{1i}|^2/\lambda$, the coefficient of $G_*^2$ is at most
$g^4\delta^2+1-g^4\le1$. It remains to show
\begin{equation}\label{mp:F27bound}
 g^4(F_i+\lambda C_i^2)\le1/27,\qquad i=2,3 .
\end{equation}

\smallskip\noindent\emph{Reduction to two endpoints.}
Fix $\mu$ and write $t'=\nu/\mu$. For $t'<1$,
\[
 \frac{(1-\mu {t'}^2)^2-(1-\mu)^2}{(1-\mu t')^2-(1-\mu)^2}
 =(1+t')\left(1+\frac{\mu t'(1-t')}{2-\mu-\mu t'}\right)
 \le 2+\frac{\mu}{4(1-\mu)} .
\]
After multiplication by $j(1+\mu)^2$ the right side is
$(1+\mu)^3(2-7\mu/4)\le4$, with maximum at $17/28$.
Since $4h\lambda\le1$, the increase of $\lambda C_2^2$ from
$t'=1$ is at most $j[(1-\nu)^2-(1-\mu)^2]/h$.
The term $j^2{t'}^2$ is increasing in $t'$, so it is largest at
$t'=1$. At $t'=1$ the expressions for $F_2+\lambda C_2^2$ and
$F_3+\lambda C_3^2$ coincide. Thus it suffices to treat $i=3$.

Put $v=1-\mu$, so $j=v(2-v)$. For $j\le\delta\le1$ consider
\[
 T_3(\delta)=F_3+\lambda C_3^2
 =\delta(2j-v^2/h)-\delta^2(1-\lambda j^2).
\]
If this function is convex its maximum occurs at an endpoint.
If concave, use $v(2-v)^3\le27/16$ to see that
$h T_3'(j)=v^2[-1+2h\lambda v(2-v)^3]\le0$.
Again the endpoints suffice. By $j^2\le4v^2$ and a completed square,
\[
 T_3(1)\le4v-(1+2h-\alpha)v^2/h-1
 \le4h/(1+2h-\alpha)-1\le h/(4-h).
\]
Thus $g^4 T_3(1)\le4^4/(3\cdot5^5)<1/27$.

\smallskip\noindent\emph{The endpoint with equal singular values.}
Let $k=1-27h\lambda/16>0$. Using $v(2-v)^3\le27/16$ again gives
$T_3(j)=j^2-jv^2/h+\lambda j^4\le j^2-kjv^2/h$.
We may assume the upper bound is nonnegative.
Set $r=v/(2-v)$ and $w'=r/(1+4r/3)$.
From $j=4r/(1+r)^2$ and $(1+r)^4\ge(1+4r/3)^3$,
\[
 T_3(j)\le\frac{16r^2(1-kr/h)}{(1+r)^4}
 \le16{w'}^2[1-(k/h+4/3)w']\le\frac{64h^2}{27(k+4h/3)^2}.
\]
The last step maximizes the cubic on the nonnegative half-line.
It remains to show $k+4h/3\ge8hg^2$. Multiplying the difference
by $48(1+g+g^2+g^3)$ gives
\[
 P(g)=384g^6-145g^4+48g^3-336g^2+48g+112 .
\]
At $g_0=7/9$ we have $P(g_0)>1/2$ and $|P'(g_0)|<5$.
Dividing $P(g)-P(g_0)-P'(g_0)(g-g_0)$ by $(g-g_0)^2$ gives a quartic
in $g$ with positive coefficients and constant term greater than $100$.
Thus $P(g)>1/2-5|g-g_0|+100(g-g_0)^2>0$, proving \eqref{mp:F27bound}.

Finally \eqref{mp:T} is continuous for fixed $h$. The estimates
following it are independent of the Ricci sign assumption, so
taking limits of the singular values covers $\mu=1$ or $\nu=0$.
Since $m_{01}-\mathcal Q_\rho=-\mathcal T$, this proves
Proposition~\ref{prop:trace}.\qed

\section{Spectral lower bounds for the trace}\label{sec:spectral}
We now use $p+s\ge u$ and $T\le5a/4$. Set
$\epsilon=c-1$, $E=\epsilon/p\le5a/8$, $d_0=1/(1+b)$,
$B=\beta/p$ and $K_s=K_1+K_2$. By \eqref{mp:k12},
\begin{equation}\label{eq:Ksbound}
0\le K_s=2-\beta(D_{11}+D_{22})-t(D_{22}-1)
\le K_* - B(1-pD_{33}),\quad K_*=2-\ell(1+1/y)\le 2(1-\ell) .
\end{equation}
Here $\tr D=1/p+1/s+1/u$. Since $P+puD\le(p+u)I$, for $\beta>0$,
\begin{equation}\label{eq:P33bound} P_{33}\le p+u(1-pD_{33})\le p(2u/\beta-1).\end{equation}
Define
\[
 M_0=4-2\beta-4u\frac{1-b}{1+b},\quad
 k_1=2u\frac{1-b}{1+b},\quad
 J(p,a)=\frac{(1+5ap/16)^2}{27}+\frac{(1-b+5ap/8)^2}{4}.
\]
\begin{lemma}\label{lem:spectral}
We have
\begin{equation}\label{eq:m01bounds}
 p[(M_0-a-\tfrac52 aup)s+a(u-p)]+k_1 K_s ps
 \ \le\ m_{01}\ \le\ J(p,a).
\end{equation}

\end{lemma}
\begin{proof}
The upper bound is the first bound in \eqref{mp:triple}, with
$\epsilon\le5ap/8$. For the lower bound recall
$a_i=A_{ii}$, $d=psu$ and $\tau=\tr P$.
Since $(\tau P-P^2)_{ii}=\sum_{k\ne i}(\adj P)_{kk}$,
\[
 m_{01}=\tr\big(M P(\tau I-2P)\big)-2d\sum_{i<j}(a_i-a_j)^2D_{kk},
\]
where $k$ is complementary to $i,j$. For $f(z)=z(\tau-2z)$
and two eigenvalues of $P$ we have
$f(p_i)-f(p_j)=(p_i-p_j)(p_k-p_i-p_j)$.
The smallest and largest eigenvalues of $f(P)$ are therefore
$u(p+s-u)$ and $p(s+u-p)$.

Set $r=p/s$ and $z=(p+s-u)/p\in[0,1]$. Then
\[
 \frac{\tr(M f(P))}{ps}
 \ge 4-rz^2-\beta(2-rz)+rTuz\ge4-2\beta-a r z .
\]
The inequalities $K_1,K_2\ge0$ imply
$\beta(D_{11}+D_{22})\le2-K_s$,
$t(D_{22}+D_{33})\le a+t$ and $(\beta+t)D_{22}\le 1$.
Consequently
\begin{align*}
 \sum_{i<j}(a_i-a_j)^2D_{kk}
 &=(1-b)^2(D_{11}+D_{22})+\epsilon^2(D_{22}+D_{33})+2\epsilon(1-b)D_{22}\\
 &\le\frac{1-b}{1+b}(2-K_s)+\frac{t(a+t)}4+\frac{t}{1+b}.
\end{align*}
Using $(a+t)/2+2/(1+b)\le b^2+2/(1+b)\le2$ gives the
lower bound in \eqref{eq:m01bounds} with $2ut$ in place of
$5aup/2$. The stated bound follows from $t\le5ap/4$.
We will also use the sharper version when $x$ is small.
\end{proof}

\subsection{How the trace bounds restrict the metric}
Drop the nonnegative term $k_1K_s ps$ in \eqref{eq:m01bounds}.
For $\beta\le4/5$ we have $M_0=4a+2\beta(1-2u d_0^2)\ge4a$, so the
coefficient of $s$ in the lower bound is positive. Set $y_0=\max(x,1-x)$.
Using $y\ge y_0$ in \eqref{eq:m01bounds} and $y\ge1-x$ in the sharper
bound with $2ut$ from the proof of Lemma~\ref{lem:spectral}, we obtain
\begin{align}
 F_{27}(x,\beta,u)&:=x\left[y_0(M_0-a-\tfrac52 a u^2 x)+a(1-x)\right]-J(ux,a)/u^2\le0,\label{mp:F}\\
 L&:=(1-x)(M_0-2ut)\le m_{01}/(pu).\label{mp:L}
\end{align}
The lower bound for $m_{01}$ grows with $s$ and its upper bound is independent of $s$. This explains the choice of $y_0$. The sign of their difference, divided by $u^2$, now restricts $x$. We locate its minima in two steps.
\begin{enumerate}
\item Fix $u\ge1/3$ and $\beta$. For $0\le x\le1/2$, $F_{27}$ is
strictly concave in $x$, since the second derivative of the first
term is at most $-2M_0+\tfrac52 a$. For $1/2\le x\le1$, set $y_0=x$
in the defining expression of $F_{27}$ and extend the resulting cubic
back to $x=0$. It has negative third derivative and
first derivative $a[1-\tfrac5{8u}(1/27+(1-b)/2)]>0$ at zero.
It first increases and then decreases on the positive half-line,
so again the minimum is at an endpoint.
\item Fix $x$. The function $F_{27}$ is concave in $\beta$ and
$u$ separately. This follows from convexity of $1-b$ and
$(1-b)/(1+b)$ in $\beta$ and the identity
\[
 \frac{J(ux,a)}{u^2}=\frac{(1/u+5ax/16)^2}{27}
       +\frac{((1-b)/u+5ax/8)^2}{4}.
\]
On the sloping boundary $\beta=u$, the quotient $(1-b)/u=1/(1+b)$ remains convex, while
\[
 \frac{d^2}{du^2}(M_0-\tfrac52 a u^2 x)=-\frac{2}{(1-u)^{3/2}}+\tfrac52 x(6u-2)<0 .
\]
Indeed $(6u-2)(1-u)^{3/2}$ attains its maximum at $3/5$, where it is less than $1/2$.
\end{enumerate}

For $h=4/5$ and $2/3$, the vertices of $1/3\le u\le1$, $0\le\beta\le\min(u,h)$ are
\[
 (u,\beta)=(1/3,0),\ (1/3,1/3),\ (h,h),\ (1,h),\ (1,0).
\]
At these vertices $F_{27}>0$ for $x=1/2,1$, and also for $x=1/6$
if $h=2/3$. For $h=2/3$ we will also use the smaller region
$u\ge1/2$. Replacing $1/3$ by $1/2$ in the list of vertices gives
$F_{27}>0$ at $x=1/8$. Each sign test involves just one square
root. Keep $a=1-\beta$ fixed and replace $b$ in $M_0,J$ by the
arithmetic--geometric mean bound
\begin{equation}\label{eq:agmroot}
 \sqrt a\ \ge\ \frac{2ar}{a+r^2}\qquad(r>0).
\end{equation}
One choice works throughout. Take $r=1-2\beta/3$, the line through the values of $\sqrt{1-\beta}$ at $0$ and $3/4$. Substitution gives $F_{27}>0$ in each test.
Since \eqref{mp:F} requires $F_{27}\le0$, we conclude
\begin{equation}\label{mp:xbound}
 \begin{array}{ll}
 u\ge1/3,\ \beta\le4/5 &\Longrightarrow\quad x<1/2,\\
 u\ge1/3,\ \beta\le2/3 &\Longrightarrow\quad x<1/6,\\
 u\ge1/2,\ \beta\le2/3 &\Longrightarrow\quad x<1/8 .
 \end{array}
\end{equation}
\begin{lemma}\label{lem:pcap}
If $2/3\le\beta\le4/5$, then $up<\beta-3/5$.
\end{lemma}
\begin{proof}
The product $up$ controls the last diagonal entry of $P$
through \eqref{eq:P33bound}. Put $v=\beta-3/5$. By \eqref{mp:tbound}
and \eqref{mp:xbound}, $u\ge\beta\ge2/3$ and $x<1/2$.
At the proposed threshold $p=v/u$ we have $x=v/u^2\le9/20$.
Since $a+v=2/5$, we have $av\le1/25$, so
\[
 \begin{aligned}
 u^2F_{27}(v/u^2,\beta,u)
 &=v(1-v/u^2)(M_0-\tfrac52 av)-J(v/u,a)\\
 &\ge v(1-v/u^2)(M_0-\tfrac1{10})
 -\frac{(1+1/(80u))^2}{27}-\frac{(1-b+1/(40u))^2}{4}.
 \end{aligned}
\]
On the rectangle $2/3\le u\le1$, $2/3\le\beta\le4/5$, the lower
bound is concave in each variable separately. Indeed, in either
variable $v(1-v/u^2)$ is positive, increasing and concave, while
$M_0-1/10$ is positive, decreasing and concave. Their product is
therefore concave, and both squares are convex.
At the four corners, \eqref{eq:agmroot} with $r=1-2\beta/3$ gives a strictly positive lower bound by substitution. Separate concavity gives positivity on the whole rectangle. Since $F_{27}>0$ also at $x=1/2$, concavity in
$x$ excludes $v/u^2\le x\le1/2$ by \eqref{mp:F}.
\end{proof}

\section{Excluding a small bracket singular value}\label{sec:smallsingular}
The comparison in Section~\ref{sec:finish} needs $u\ell\le2/3$. Since $u\ell=\beta=1-b^2$, it suffices to prove $b^2>1/3$.
\begin{proposition}\label{prop:betabound}
Under the assumption $\Ric_g\le0$ we have $\beta<2/3$.
\end{proposition}
The smallest singular value $b$ corresponds to the third axis. To distinguish this axis in the trace of Section~\ref{sec:trace}, we use the cofactor matrix $C$ and replace the antilinear weight by $C/c$. The cubic term then contains
\[
 M-b^2I=\diag(\beta+t,\beta,0).
\]
The two surviving entries give two determinants with the same
third column. We can therefore complete both squares with a
single coefficient and estimate the remaining terms using the
first two rows and columns of $K_0$. The argument includes $c=1$.
Here $I$ again denotes the identity.

The scalar comparison we will obtain is as follows. For $q=P_{33}$,
$a=b^2$, and with $(\,\cdot\,)_+$ denoting the positive part, it reads
\[
 10\beta-6
 \ \le\ \Gamma+\tfrac14aq(12a-2\beta^2)_+ +2\eta_0-4\sigma_0 .
\]
We start from the trace inequality \eqref{mp:hc}. The two determinants
give a lower bound for $F_3$ in \eqref{mp:det2}. The error term $\Gamma$
in \eqref{mp:hm} arises when we expand the principal minors in $m$
and complete a square. We bound it using the eigenvalue gap in
\eqref{mp:gap}.
Both $\eta_0=tD_{33}$ and the correction $\sigma_0$ depend on the last
diagonal entry of $D$. Keeping $2\eta_0-4\sigma_0$ together until
\eqref{mp:hfinal2} lets us complete a square and show that the
right-hand side is too small when $\beta\ge2/3$.

\subsection{A trace weighted by cofactors}
In this section we use the local notation
\[
 B=\cof W,\quad Y=WA,\quad J=\adj Y=CB,\quad Q=dD,\quad
 \gamma=\det A,\quad \sigma=\tr C^2 .
\]
Put $h=\|Y\|_F^2=N-n$, $v=\tr Y$, $w=\tr J$ and
\[
 m=4\tr(C^2Q)-n^2,\quad
 \Phi_4(Y)=(h-|v|^2/2)^2+\|2J+vY-v^2I/2\|_F^2 .
\]
For $U=Y+bI$ define
\[
 \Omega=\|U\|_F^2,\quad
 F_3=\frac2b\re\tr\big((M-aI)(\adj U)U^*\big),\qquad
 F_2=(c-1)^2[(1-a/c)n-\Omega].
\]
The advantage of shifting $Y$ by $bI$ will appear when we
expand $F_3$ along the first two columns. Our first task is to
separate this term from $m$, the quadratic correction $F_2$
and a single error $\xi$ involving $D_{23}$. We claim
\begin{equation}\label{mp:hc}
 0\ge m+F_3+F_2-\xi,\qquad
 \xi=ctd\,|D_{23}-bD_{32}|^2 .
\end{equation}

\smallskip\noindent\emph{Eliminating inverses.}
For a complex matrix $L$ set $V_L=\bar D^{1/2}L^*XP^{1/2}$.
Expansion gives
\[
 R(L)=\tfrac12\|V_L-V_L^t\|_F^2
 =\tr(XPX^* L\bar D L^*)-\tr(XL^t\bar X L^*)\ge0 .
\]
For $\lambda>0$ pair $d\,\Ric$ with the positive semidefinite real
operator $\lambda(I+C\mathcal C/\lambda)D(I+C\mathcal C/\lambda)$.
Take half the real trace and subtract $\lambda R(W+C/\lambda)$.
The subtraction preserves the upper bound zero and cancels
the terms in which $XPX^*$ is paired with an inverse matrix.
We keep $\lambda$ free to separate the two diagonal terms
from the cross term.
Using $W\bar D\bar W=D-I$,  $T'=XW=WAW+(\det W)A=(XW)^t$
and \eqref{mp:sq}, we get
\begin{align}
 0&\ge\tr H_d(\lambda D+C\bar D C/\lambda)
    +2\re\tr(K_d\bar D C)-\lambda R(W+C/\lambda)\notag\\
  &=Z_*-\lambda U_1-U_2/\lambda,\label{mp:hc1}\\
 U_1&=d\tr K_0D-\|X\|_F^2,\qquad
 U_2=d\tr(K_0 C\bar D C)-\tr(XC\bar X C),\notag\\
 Z_*&=2\re\tr\big[(K_d-XPX^*W)\bar D C+XW\bar X C\big].\notag
\end{align}

Define $d_{ij}=d|a_iD_{ij}-a_jD_{ji}|^2$,
$D_1=\sum_{i<j}d_{ij}$ and $D_2=\sum_{i<j}m_k^2 d_{ij}$.
We have
\begin{align}
 U_1+D_1&=3n-2N-(2/\gamma)\re\tr(MJY^*),\notag\\
 U_2-D_2&=n\sigma-6\gamma^2-2\gamma\re\tr(JY^*).\label{mp:hc2}
\end{align}
To check this put $c_i=C_{ii}$ and
$G_i=n-m_i\tr P+m_iQ_{ii}-\sum_j|X_{ij}|^2$.
Using $dD_{ii}D_{jj}=P_{kk}+d|D_{ij}|^2$ and \eqref{mp:K},
\begin{align*}
 dD_{ii}K_i&=G_i+\sum_j|X_{ij}|^2+d\sum_{j\ne i}(m_k-m_i)|D_{ij}|^2,\\
 G_i&=n-2m_i+\sum_j(m_i-m_j)|W_{ij}|^2-(2m_i/\gamma)\re(JY^*)_{ii}.
\end{align*}
The second line uses $Q=(\tr P-1)I-P+\bar B B$.
Combining the first line with the off-diagonal entries of $K_0$
gives $U_1+D_1=\sum G_i$ and
$U_2-D_2=\sum c_i^2G_i+\sum_{i<j}|c_iX_{ij}-c_jX_{ji}|^2$.
The last squared term is $m_k(m_i-m_j)^2|W_{ij}|^2$,
cancelling the corresponding terms from the second line.

\smallskip\noindent\emph{Cross terms.}
Set $S=(K_d-XPX^*W)\bar D C$. Then \eqref{mp:ric} yields
\begin{align*}
 \tr S={}&2\tr(C^2Q)+\gamma\tr(XP)
 +\gamma\tr\big(A[(\tr P)I-P-Q]W\big)\\
 &+\tr\big((M-Y^*Y)Y(\bar v I-Y^*)\big).
\end{align*}
Specifically the scaled complex linear output part is
$XPX^*+d[(\tr D-1)M-A\bar D A]$. Subtracting this entire
expression times $W$ from the antilinear output leaves
$XPA\bar P$. For the remaining correction use
$d[(\tr D-1)D-D^2]=(\tr P)I-P-Q=I-\bar B B$.
In the input term polarization of the determinant gives
\[
 d\tr\big(F(\bar D\bar W,AWA)\bar D C\big)
 =\tr\big(P F(\bar W,C)AWA\big),\qquad F(\bar W,C)=\bar v A-A\bar W A .
\]
Transposition and $A\bar P A=M-Y^*Y$ give the final term of
$\tr S$. On the other hand,
\[
 \tr(XW\bar X C)=\gamma\tr(Y(I-P))+\tr(Y^2J^*)
   +\gamma(\det W)(\bar v+\tr A\bar B).
\]
The terms containing $\det W$ cancel by $BW=(\det W)I$.
For the quartic terms, $Y^2-vY=J-wI$ gives
\[
 \|Y^2\|_F^2-\bar v\tr(Y^2Y^*)
 =\tr(Y^2J^*)-\bar w\tr(Y^2).
\]
Collecting terms and using $\gamma AB=MJ$ and $h=N-n$, we obtain
\begin{align}
 Z_*={}&m+\Phi_4(Y)+2\re\tr M[J+(vI-Y)Y^*]+4\gamma\re v+N(n-h).
 \label{mp:hc3}
\end{align}
Here $\Phi_4(Y)=h^2+4\re\tr(Y^2J^*)-2\re(\bar w\tr Y^2)$.

\smallskip\noindent\emph{Translation.}
Put $r=\gamma/\lambda$. Equations~\eqref{mp:hc2} and
\eqref{mp:hc3} give
\begin{align*}
 &Z_*-\lambda(U_1+D_1)-(U_2-D_2)/\lambda\\
 &\quad=m+\Phi_4(Y+rI)+\tfrac2r\re\tr\big[(M-r^2I)\adj(Y+rI)(Y+rI)^*\big]\\
 &\qquad +(2\lambda-N+r^2)\|Y+rI\|_F^2
              -(\lambda-N+\sigma/\lambda-r^2)n .
\end{align*}
Indeed $\adj(Y+rI)=J+r(vI-Y)+r^2I$. The two quantities squared
in $\Phi_4$ change by $-r\re v-3r^2/2$ and $rY+r^2I/2$,
respectively. The coefficients of $r,r^2,r^3,r^4$ in $\Phi_4(Y+rI)$
are $4\re\tr(JY^*)$, $2(|v|^2-h+\re w)$, $4\re v$ and $3$.
The last three powers cancel upon substitution. Take $\lambda=c$,
so $r=b$ and the last line is $F_2$. In \eqref{mp:hc1} restore
$cD_1-D_2/c$. Only the pair $23$ can have negative coefficient,
and it contributes $-\xi$. Dropping $\Phi_4(U)$ gives \eqref{mp:hc}.

\subsection{A common column in two determinants}
Write
\[
 W=\begin{pmatrix}V&g\\g^t&z\end{pmatrix},\quad
 P=\begin{pmatrix}P_2&l\\l^*&q\end{pmatrix},\quad
 U_0=\diag(c,1),\quad L=|1+z|^2+\|g\|^2,\quad \chi=q/L .
\]
Thus $q=1-|z|^2-\|g\|^2>0$ and $0<L<4$.
We record a determinant estimate that does not require the matrix $Z'$
below to be symmetric.

\begin{lemma}\label{lem:column}
Write $E=I+Z'=[x\ y\ v_0]$ with $v_0=(g^t,1+z)^t$ and put $j_0=(1+\chi)v_0-e_3$.
Then $\|j_0\|=1$ and
\begin{equation}\label{mp:det}
 2\chi\re\det E\ge\Delta(Z')+\|E^*j_0-v_0\|^2,\qquad
 \Delta(Z')=1-\|Z'\|_F^2-2\re\det Z'.
\end{equation}
\end{lemma}
\begin{proof}
The vector $j_0$ is the second intersection of the line $-e_3+\R v_0$ with the unit sphere, since $(1+\chi)\|v_0\|^2=2\re(v_0)_3$.
In particular $v_0^*j_0=(v_0)_3$. Expand along the columns to obtain
\[
 \begin{aligned}
 2\chi\re\det E-\Delta(Z')
 &=\|E\|_F^2+2\re\big[(1+\chi)\det E-\tr\adj E\big]\\
 &=\|x+\overline{y\times j_0-e_2\times v_0}\|^2
     +|y^*j_0-(v_0)_2|^2 .
 \end{aligned}
\]
The second equality uses $\|y\times j_0\|^2=\|y\|^2-|y^*j_0|^2$ and
$(y\times j_0)^*(e_2\times v_0)=\bar y_2\overline{(v_0)_3}-(y^*v_0)\overline{(j_0)_2}$.
Project the first vector onto $j_0$. Its scalar component is $j_0^*x-\overline{(v_0)_1}$. These are precisely the two possibly nonzero components in \eqref{mp:det}, up to conjugation.
\end{proof}

Let $\lambda_i=m_i-a$, $i=1,2$. Replace column $i$ of $Y/b$ by
$(Y/b)^*e_i$ to form $Z_i'$. Expansion along that column gives
$\det(I+Z_i')=((\adj U)U^*)_{ii}/b^3$ and
$\det Z_i'=(JY^*)_{ii}/b^3$.
The last column of $Y/b$ is exactly that of $W$, since
$Ae_3=be_3$. Both replacements preserve this column, so the same
$\chi$ applies twice. Multiplying \eqref{mp:det} by $a\lambda_i$
and summing over $i=1,2$ gives $\chi F_3$ on the left, since
$a/b^3=1/b$. Thus
\begin{align}
 \chi F_3 &\ge \mathcal D+\mathcal J+
       \sum_{i=1}^2\lambda_i|(1+\chi)T'_{i3}+2b\chi g_i|^2,\label{mp:det2}\\
 \mathcal D&=a\sum_{i=1}^2\lambda_i\Delta(Z_i'),\qquad
 \mathcal J=\lambda_1|\chi(bg_2+\bar g_2)-(1+\chi)\bar l_2|^2 .\notag
\end{align}
Indeed, for $E=I+Z_i'$ and $\{i,j\}=\{1,2\}$, the two components are
\[
 \begin{aligned}
 b(E^*j_0-v_0)_i&=(1+\chi)T'_{i3}+2b\chi g_i,\\
 b(E^*j_0-v_0)_j&=\chi(bg_j+a_j\bar g_j)-(1+\chi)a_j\bar l_j .
 \end{aligned}
\]
Here $l=-V\bar g-\bar z g$ and $T'_{\{1,2\},3}=(VU_0+bzI)g$. We keep the second square only for $j=2$.

Set $\epsilon=c-1$, $\theta=\lambda_1+\lambda_2$,
$\rho_1=\sqrt{\lambda_1/c}$, $\rho_2=\sqrt{c\beta}$, $\rho_3=0$.
The weights are chosen so that $\rho_i^2m_i/\gamma=\lambda_i/b$
for $i=1,2$. Thus the cubic terms in $\mathcal D$ are precisely
those in $\sum_i\rho_i^2G_i$. The second formula for $G_i$ gives
\begin{align*}
 \mathcal D-\sum_i\rho_i^2G_i
  ={}&\epsilon^2[(1+a/c)n-\theta]+(1-a/c)t^2|W_{12}|^2\\
     &+(1-1/c)(\beta+t)^2|g_1|^2-\epsilon\beta^2|g_2|^2 .
\end{align*}
Here $a\Delta(Z_i')=a-h+\sum_j(m_i-m_j)|W_{ij}|^2-
(2/b)\re(JY^*)_{ii}$, so the cubic terms cancel.
For $R_0=\diag(\rho_i)$ the earlier square gives
\begin{align*}
 0&\le -\tr(H_d R_0DR_0)+R(R_0 W)\\
 &=\sum_i\rho_i^2G_i+\sum_{i<j}(\rho_i-\rho_j)^2(|T'_{ij}|^2+dm_k|D_{ij}|^2)
       -d\sum_{i<j}|\rho_i a_iD_{ij}-\rho_j a_j D_{ji}|^2 .
\end{align*}
This follows by substituting $XPX^*=XX^*-T'(T')^*$ and the formula
for $dD_{ii}K_i$ in the first line.
Since $\rho_1^2-\rho_2^2=ta/c\ge0$, the two terms involving
$D_{12}$ have nonpositive sum. Thus if $n\ge\theta$,
\begin{align}
 -\mathcal D\le {}&(\rho_1-\rho_2)^2|T'_{12}|^2
   +\epsilon\beta^2|g_2|^2+D_\Delta+\sum_{i=1}^2\rho_i^2|T'_{i3}|^2,\label{mp:Gram}\\
 D_\Delta={}&dt(\rho_2^2|D_{23}|^2-\rho_1^2|D_{13}|^2).\notag
\end{align}

\subsection{The principal plane and the third column}
Assume for a contradiction that $\beta\ge2/3$, so
$0<a\le1/3$ and $t\le a$. Put
\[
 Z=P_2-ll^*/q,\quad \eta_0=tD_{33},\quad
 C_1=\frac{\beta}{1+\eta_0},\qquad C_2=\frac{\beta+t}{1+t-\eta_0}.
\]
By \eqref{mp:k12} and the positive semidefiniteness of the leading
$2\times2$ principal submatrix of $K_0$,
\[
 t/q\le\eta_0\le a,\quad
 I\ge Z\ge\diag(C_1,C_2),\qquad
 \frac{\beta|g_1|^2}{a+\eta_0}
   +\frac{(\beta+t)|g_2|^2}{a-\eta_0}\le q .
\]
Indeed $Z^{-1}$ is the upper left principal block of $D$ and
$K_1K_2\ge|c\bar D_{12}-aD_{12}|^2\ge\beta(\beta+t)|D_{12}|^2$,
which give $Z^{-1}\le\diag(C_1^{-1},C_2^{-1})$.
The Schur complement gives
$W\bar W\le\diag(1-C_1,1-C_2,1)$.
Multiplication of $W$ on the left by the inverse square root
of this diagonal matrix produces a contraction. Apply it to the
last coordinate vector. When $\eta_0=a$, the second row vanishes
and the corresponding fraction is omitted.

Write $e_i=Z_{ii}-C_i\ge0$. We keep these excesses in the lower
bound for $m$ because they will control $\xi$ and the term
containing $T'_{12}$. First we estimate the contribution from
$C_1,C_2$ alone. We have
\[
 c^2 C_1+C_2=2\beta+t+\sigma_0,\qquad
 \sigma_0=\frac{(\eta_0-t)(2\beta\eta_0+at+t\eta_0)}
                 {(1+\eta_0)(1+t-\eta_0)}
 \ge\frac{2\beta(1-q)\eta_0^2}{1+aq},
\]
where the inequality uses $t\le q\eta_0$ and $\eta_0\le a$.
Since $P_2\ge Z$, we get $n\ge2\beta+t=\theta$.
Consequently $h=N-n\le3a$ and
$\sqrt{\Omega}\le\sqrt h+\sqrt{3a}$. Hence $\Omega\le12a$ and
\[
 F_2/(aq)\ge -aq(12a-2\beta^2)_+/4 .
\]
Here $(\,\cdot\,)_+$ denotes the positive part, and
$\epsilon\le t/2\le aq/2$.
Write $\alpha\ge\alpha'$ for the eigenvalues of $U_0\bar P_2 U_0$
and $\nu\ge\nu'$ for those of $P_2$. Set $\delta=\nu-\nu'$.
The trace and the sum of the principal minors of order two of
$A\bar P A$ are, respectively,
\[
 n=\alpha+\alpha'+aq,\qquad
 \tr(C^2Q)=\alpha\alpha'+aq\tr(U_0\bar Z U_0).
\]
The leading minor is $\alpha\alpha'$. The two minors involving
the third index sum to $aq\tr(U_0\bar Z U_0)$ by the definition
of $Z$. Substituting into $m=4\tr(C^2Q)-n^2$ and completing a
square gives
\begin{align}
 \frac m{aq}
 &=4(\tr U_0\bar Z U_0-\alpha)-\Gamma\notag\\
 &\ge 4(2\beta-u+\sigma_0+c^2e_1+e_2)-\Gamma,\qquad
 \Gamma=\frac{(\alpha-\alpha'-aq)^2}{aq}.\label{mp:hm}
\end{align}
We used $\alpha\le(1+t)u$.
As $U_0\bar P_2 U_0$ and
$\bar P_2^{1/2}U_0^2\bar P_2^{1/2}$ have the same spectrum,
$\alpha-\alpha'\le\delta+t$. From $t\le aq$ and $p+s\ge u$,
\begin{equation}\label{mp:gap}
 \Gamma\le\max\{aq,\delta^2/(aq)\},\qquad
 \delta=2\nu+q-p-s-u\le q,\qquad \delta\le\frac{2a}{1+a}.
\end{equation}
The last inequality follows from
$1/(1-\delta)+1\le\tr P_2^{-1}\le\tr Z^{-1}\le 2/\beta$.

\smallskip\noindent\emph{Two square terms.}
Since $d=q\det Z$, \eqref{mp:k12} gives
$dK_1\le q(1+t-\eta_0)e_2$ and $dK_2\le q(1+\eta_0)e_1$.
From $K_0\ge0$, $XPX^*\le dK_0$ and
$W^*DW=\bar D-I$,
\begin{align*}
 \xi/(aq)&\le ct d K_2K_3/(aq)\le 4c^2 e_1,\\
 (\rho_1-\rho_2)^2|T'_{12}|^2/(aq\chi)
 &\le\frac{t^2 a^2}{4\beta}\frac{dK_1(D_{22}-1)}{aq\chi}
 \le\frac{a^4 q}{\beta^2}e_2\le4e_2 .
\end{align*}
The first line uses $|D_{23}-bD_{32}|\le|(K_0)_{23}|$
and $K_3\le N\le8/3$. The second uses $D_{22}\le1/\beta$
and $L<4$.

\smallskip\noindent\emph{A difference of squares.}
To compare $D_\Delta$ with the square $\mathcal J$ we need
an upper bound involving $l_2$ alone. We keep the negative term
in $D_\Delta$ to eliminate $l_1$. Let $w_0=(D_{13},D_{23})^t$, so $Zw_0=-l/q$.
Since $Z\le I$ and $Z_{22}\ge\beta>1/2$,
$Z_{22}^2-|Z_{12}|^2\ge Z_{22}\det Z$.
Indeed $|Z_{12}|^2\le(1-Z_{11})(1-Z_{22})$ bounds the difference
below by $(1-Z_{11})(2Z_{22}-1)$. For $w_0=(w_1,w_2)^t$,
\[
 |(Zw_0)_2|^2-(Z_{22}^2-|Z_{12}|^2)(|w_2|^2-|w_1|^2)
       =|Z_{22}w_1+Z_{12}w_2|^2 .
\]
Since $\rho_2^2/Z_{22}\le c\beta/(\beta+t)\le1$,
it follows that $D_\Delta\le(t/q)|l_2|^2$.
Set $A_*=(t/q)/(\beta+t)\le1/2$. Completing a square in $l_2$ gives
\[
 \frac{D_\Delta-\mathcal J}{\chi}
 \le\frac tq\frac{\chi(1+b)^2}{(1+\chi)^2-A_*}|g_2|^2
 \le\tfrac34\eta_0|g_2|^2 .
\]
The fraction in the middle is at most
$(1+\sqrt{1/3})^2/(2+2\sqrt{1/2})<3/4$.

\smallskip\noindent\emph{The final two terms.}
Combine \eqref{mp:hc}, \eqref{mp:det2}, \eqref{mp:Gram} and
\eqref{mp:hm}. Complete squares in $T'_{i3}$ using
$(1+\chi)^2>c$ and
\[
 \rho_i^2|T'_{i3}|^2-\lambda_i|(1+\chi)T'_{i3}+2b\chi g_i|^2
 \le\frac{4a\chi^2\lambda_i\rho_i^2|g_i|^2}{(1+\chi)^2\lambda_i-\rho_i^2}.
\]
The preceding bounds, with division by $aq\chi$ for the common
column terms, give
\begin{align}
 4(2\beta-u+\sigma_0)-\Gamma-aq(12a-2\beta^2)_+/4
 &\le L_1|g_1|^2/q+L_2|g_2|^2/q\le 2(a+\eta_0),\label{mp:hfinal}\\
 L_1&=\frac{4(\beta+t)\chi}{c(1+\chi)^2-1},\notag\\
 L_2&=\frac{4c\beta\chi}{(1+\chi)^2-c}
             +\frac{\epsilon\beta^2}{a\chi}+\frac{3\eta_0}{4a}.\notag
\end{align}
For the last inequality use
$(\beta+t)/c=\beta+\epsilon(1+a/c)$,
$\chi+\epsilon/(c\chi)\ge2\sqrt{\epsilon/c}$ and
$c\epsilon(1+a/c)^2\le\tfrac76\cdot\tfrac16\cdot(\tfrac43)^2<\beta^2$
to obtain $L_1\le2\beta$. Also $\epsilon/\chi\le2\eta_0$,
so $(1+\chi)^2>c$ and
\[
 \frac{a-\eta_0}{\beta+t}L_2
 \le\frac{2(a-\eta_0)}{1-\eta_0}
    +\frac{2\beta\eta_0(a-\eta_0)}a+\frac{3\eta_0(a-\eta_0)}{4a\beta}
 \le2a+\frac{3\eta_0}{4\beta}\le2(a+\eta_0).
\]
Here $(a-\eta_0)/(1-\eta_0)\le a-\beta\eta_0$.
Apply the joint bound on $g_1,g_2$ above.

\subsection{Bounding the last diagonal entry of \texorpdfstring{$P$}{P}}
Using $a=1-\beta$ and $u\le1$ in \eqref{mp:hfinal} gives
\begin{equation}\label{mp:hfinal2}
 10\beta-6\le\Gamma+aq(12a-2\beta^2)_+/4+2\eta_0-4\sigma_0 .
\end{equation}
For $q<1$, completing a square in $\eta_0$ gives
$2\eta_0-4\sigma_0\le(1+aq)/(8\beta(1-q))$.

\smallskip\noindent\emph{The range $2/3\le\beta\le4/5$.}
Put $v_1=\beta-3/5$, $k=2/\beta-1$. By \eqref{eq:P33bound} and Lemma~\ref{lem:pcap}, $q\le upk<v_1 k$. The advantage of $v_1$ is that the left side of \eqref{mp:hfinal2} is exactly $10v_1$.
Since $\Gamma\le q/a$ by \eqref{mp:gap} and $a\le1/3$,
\[
 10v_1\le q/a+7q/27+3/16+q/[4(1-q)] .
\]
Now $k\le2$ and $1/k-v_1=2/(2-\beta)+(2-\beta)-12/5>2/5$ by the arithmetic--geometric mean inequality. Thus $q/(1-q)<5v_1/2$. Divide by $v_1$ to get
\[
 10<2/\beta+1/a+14/27+5/8+3/(16v_1).
\]
The right side is convex in $\beta$ and less than ten at both endpoints, a contradiction.

\smallskip\noindent\emph{The range $\beta\ge4/5$.}
Now $a\le1/5$. Write $2\eta_0=2q\eta_0+2(1-q)\eta_0$ and complete the square only in the second term. The bound on $\sigma_0$ gives
\[
 2\eta_0-4\sigma_0\le2aq+(1-q)\frac{1+aq}{8\beta}
 \le2q/5+(1-q)/5 .
\]
Since $a(12a-2\beta^2)_+/4<1/10$, \eqref{mp:hfinal2} implies $4-10a\le\Gamma+1/5+q/3$.
By \eqref{mp:gap}, it suffices to bound $\delta^2/(aq)+q/3$ on $\delta\le q\le1$. This convex function takes its maximum at an endpoint. Using $\delta\le2a/(1+a)$, we get
\[
 \Gamma+q/3\le\max\left\{a+1/3,\frac{4a}{(1+a)^2}+1/3,
                 \frac{2+2a/3}{1+a}\right\}<2-a .
\]
For $\delta=0$ the first term suffices. But $2-a+1/5\le4-10a$, a contradiction. This proves Proposition~\ref{prop:betabound}.\qed

\section{Using the same minors for both errors}\label{sec:minors}
We now know $\beta<2/3$. Recall $x=p/u$, $y=s/u$,
$B=\beta/p$, $\ell=\beta/u$, $E=(c-1)/p$, $d_0=1/(1+b)$.
We use the following quantities throughout the comparison.
\begin{equation}\label{eq:H1}
 \begin{gathered}
 H_1=4\sum_{i<j}a_i a_j(\im D_{ij})^2,\quad
 z=|D_{13}|^2+|D_{23}|^2,\quad Z=d_0^2\ell+2d_0Ex,\\
 Y_0=\sqrt c\,(1-x)(1-y)/x,\qquad
 L=(1-x)(M_0-2ut).
 \end{gathered}
\end{equation}
By \eqref{mp:L}, $L\le m_{01}/(pu)$. Also
$Y_0^2\le c(1-x)^2\le1-x$ because $1-y\le x$ and $c\le1+5x/8$.

The same principal minors that bound the imaginary part of $D$
also bound the entries above $D_{33}$. The point of keeping
these bounds together is that the errors $I_I$ and $O$ in
\eqref{mp:triple} cannot both take their largest values.

\begin{lemma}\label{lem:minorbounds}
Put $J_P=4\sum_{i<j}a_i a_j(\im P_{ij})^2$. Then
\begin{align}
 H_1+(1-bc)^2z&\le N K_s\le 2N(1-\ell),\label{eq:imagbound}\\
 \sqrt{J_P}&\le p(Y_0+s\sqrt{H_1}).\label{eq:Jpbound}
\end{align}
For $x\le1/8$ set
\[
 v=\frac{1-2x}{1-x},\quad h(x)=\frac{2}{1-x},\quad
 C_*=16-3u^2,\qquad
 W_0=\frac{xC_*}{v^2}\,\frac{Z}{Z+xh(x)} .
\]
In this range,
\begin{equation}\label{eq:tracebound}
 L\le\frac{m_{01}}{pu}\le
  2x(Y_0+s\sqrt{H_1})^2+\frac{C_*}{4}xE^2+
        W_0\big(2N(1-\ell)-H_1\big).
\end{equation}
\end{lemma}

\begin{proof}
For $\{i,j,k\}=\{1,2,3\}$ the principal minors of $K_0$ give
\[
 (a_i a_j-a_k^2)^2|D_{ij}|^2+
 4a_i a_j a_k^2(\im D_{ij})^2\le K_iK_j .
\]
For $13,23$ use $a_k^2\ge1$ and $c^2-b\ge|1-bc|$.
The right sides sum to $K_s(N-K_s)$. For $12$ use
$(c+a)^2(\im D_{12})^2\le K_1K_2\le K_s^2/4$ and
$c/(c+a)^2\le1$. This proves \eqref{eq:imagbound}.

The function $\lambda+ps/\lambda$ has the same value $p+s$ at
$p$ and $s$. Thus for a unit $u$-eigenvector $w$ of $P$,
\[
 P+psD=(p+s)I_3+(1-x)(u-s)ww^*.
\]
Writing $w=w_1+\ii w_2$ with real $w_i$ gives
$\sum_{i<j}(\im(ww^*)_{ij})^2\le\|w_1\|^2\|w_2\|^2\le1/4$.
Since $a_i a_j\le c$, the triangle inequality gives
\eqref{eq:Jpbound}.

\smallskip\noindent\emph{Projection onto the third axis.}
Assume $x\le1/8$. Take $W=U\diag(q_i)U^t$ and put
$\delta_i=|U_{3i}|^2$. The third diagonal entry of $pD$ is
$\delta_1+(p/s)\delta_2+x\delta_3$. Define
\[
 \theta=\begin{cases}
 \delta_1(1-\delta_1)&\text{if }\delta_1\ge1/2,\\
 1/4&\text{if }\delta_1<1/2 .
 \end{cases}
\]
We claim that
\begin{equation}\label{eq:sharebound}
 ZB\theta\le\frac{W_0}{C_*}\big(2N(1-\ell)-H_1\big).
\end{equation}
In fact, \eqref{eq:Ksbound} and \eqref{eq:imagbound} give
\[
 2N(1-\ell)-H_1\ge NB(1-pD_{33})+(1-bc)^2z .
\]
The variance of $pD$ on the third axis satisfies
\[
 v^2\delta_1(1-\delta_1)\le p^2z
     \le(1-pD_{33})(pD_{33}-x).
\]
For the first bound retain the pairs containing $1$ in the
variance of $1,p/s,x$ with weights $\delta_i$, and use
$1-p/s\ge v$. For the second use $(I_3-pD)(pD-xI_3)\ge0$.
By Lemma~\ref{lem:slope}, $T=t/p\le(1+x)a\le a/(1-x)$. Since
$(1-bc)^2=(c-b)^2-\beta t$ and
$(c-b)^2/p^2=E^2+ZB/x$, we get
\[
 2N(1-\ell)-H_1\ge Bp^2z\left[Z/x+N/(1-x)-T\right]
                      \ge Bp^2z\left[Z/x+h(x)\right].
\]
This proves \eqref{eq:sharebound} for $\delta_1\ge1/2$.

If $\delta_1<1/2$, then $1-pD_{33}\ge v/2$. There is nothing
to prove if $B=0$. Otherwise \eqref{eq:Ksbound} gives
$v/2\le2/B-x-p/s$. Since $v\ge6/7$ and
$v+4x\ge1$, we have $B\le4$, $\beta\le1/2$, and $N\ge5/2$.
Consequently
\[
 Z/x+h(x)=d_0^2 B+2d_0 E+h(x)
 \le 4\cdot\tfrac5{12}+\tfrac58+\tfrac{16}7<5\le 2N/v.
\]
Together with $2N(1-\ell)-H_1\ge NBv/2$ this proves
\eqref{eq:sharebound}.

\smallskip\noindent\emph{Two columns and one square.}
Put $Q=q_1+q_2$, $V_i=\sum_{j\ne i}|W_{ij}|^2$ and
$V'_i=\sum_{j\ne i}|P_{ij}|^2$. We have
\[
 V_i\le Q^2/4,\quad V'_i\le(u-p)^2/4,\qquad
 V_3\le Q^2\theta,\quad V'_3\le(u-p)^2\theta.
\]
For the first bound use the argument for the off-diagonal
column of $B$ in Section~\ref{sec:trace}. For the second,
$V'_i\le(P_{ii}-p)(u-P_{ii})$ by $(P-pI_3)(uI_3-P)\ge0$.
When $\delta_1\ge1/2$, we have
$|W_{33}|\ge q_1\delta_1-q_2(1-\delta_1)\ge0$ and
$\sum_j|W_{3j}|^2\le q_1^2\delta_1+q_2^2(1-\delta_1)$.
Subtract the squared lower bound to get $V_3\le Q^2\theta$.
Also $P_{33}\le p+(u-p)(1-\delta_1)\le(p+u)/2$, giving
the last estimate.

Set $k^2=\epsilon^2/4+[(c-b)^2-\epsilon^2]\theta$.
Splitting the three pairs into those involving the first and
third axes gives
\[
 O\le Q k,\qquad I^2-J_P=\sum_{i<j}(a_i-a_j)^2|P_{ij}|^2
                   \le (u-p)^2 k^2 .
\]
Since $I_R\le(u-p)k\le Qk$, the following quadratic in $I_R$
is increasing up to the endpoint $(u-p)k$. Hence
\begin{align*}
 m_{01}-2J_P
 &\le 2(u-p)^2 k^2-2I_R^2+4Q k(Q k+I_R)\\
 &\le 4Q(Q+u-p) k^2\le C_* k^2 .
\end{align*}
For the last step use $Q\le2-u/2$ and
$Q^2=4-2(p+s)-(q_1-q_2)^2\le4-2u-(1-2x)^2u^2/4$.
Indeed $s-p\ge u-2p$, and the remaining inequality is
$2+(1-2x)^2+4x(2/u-1/2)\ge3$.
Since $k^2/(pu)=xE^2/4+ZB\theta$, the estimates
\eqref{eq:Jpbound} and \eqref{eq:sharebound} now prove
\eqref{eq:tracebound}.
\end{proof}

\section{A lower bound for the largest eigenvalue of \texorpdfstring{$P$}{P}}\label{sec:largest}
\begin{proposition}\label{prop:ularge}
Under the assumption $\Ric_g\le0$ we have $u>1/2$.
\end{proposition}
\begin{proof}
Suppose $u\le1/2$. We use \eqref{mp:imagtrace}. As
$c^2\le2/(2-u)$ and $b^2\ge1-u$, we have
$c/b\le\sqrt{8/3}$. Hence $(a_i+a_j)^2/(4a_i a_j)\le9/8$
and $I_I^2\le9J_P/8$. Recall that
\[
 \frac{4G_*^2}{pu}=xE^2+ZB,\qquad B=\ell/x.
\]

\smallskip\noindent\emph{When $x\le1/6$.}
We first show $B<16$. Otherwise $x\le\ell/16\le1/16$, so
\eqref{eq:tracebound} applies and $W_0\le16x(15/14)^2\le19x$.
By \eqref{eq:imagbound}, the coefficient of $W_0$ is nonnegative.
We may therefore replace $W_0$ by $19x$. Completing the square gives
$2(1+u\sqrt{H_1})^2-19H_1\le 2/(1-2u^2/19)$.
Since $E\le5/8$, $N\le25/8$ and $d_0^2\le3/8$, we get
\[
 \tfrac{15}{16}\big(4-\tfrac{11}8-\tfrac5{128}\big)
 \le L\le x[4+38N(1-\ell)]\le\tfrac14+\tfrac{38}{64}\tfrac{25}8 ,
\]
a contradiction.

Now use $N\le13/4$, $s\le1/2$ and $Y_0\le1$ in
\eqref{eq:Jpbound}. By $(1+r)^2\le2+2r^2$ we obtain
\begin{align*}
 4-\tfrac{11}8\ell-\tfrac{37}8 x
 &\le L\le \frac{m_{01}}{pu}\\
 &\le\tfrac92 x\big(1+\tfrac{13}8(1-\ell)\big)
       +\tfrac9{32}\big(\tfrac{25}{64}x+\tfrac58\ell+\tfrac38\ell^2/x\big).
\end{align*}
Thus
\[
 4\le(17-7\ell)x+\tfrac{25}{16}\ell+\frac{\ell^2}{9x}.
\]
The right side is convex in $x$. At $x=1/6$ it is convex in
$\ell$ and less than four at $\ell=0,1$. At $x=\ell/16$ it
increases up to $\ell=1$, where it too is less than four. At $\ell=0$,
we interpret the endpoint $(x,\ell)=(0,0)$ of this edge by continuity.

\smallskip\noindent\emph{When $x>1/6$.}
Now \eqref{mp:xbound} gives $u<1/3$, so we can use the
factor $7u^2$ in \eqref{mp:imagtrace}. Put
$r=\sqrt{xy}$, $v=\min(r,1-r)$ and $q=(1-x)(1-y)/r^2$.
Since $x+y\ge1$ and $x+y\ge2r$, we have
$q\le1$, $r^2q\le v^2$ and $r^2(1+q)\le r$.
Using $c\le9/8$, $N\le13/4$ and \eqref{eq:Jpbound}, we get
\[
 \frac{J_P}{ps}\le r^2(\sqrt c\,q+u\sqrt{H_1})^2
 \le r^2(1+q)(cq+u^2 H_1)
 \le \tfrac94 v^2+\tfrac{13}{18}r(1-\ell).
\]
Here $c/b\le3/2$, hence $I_I^2\le25J_P/24$. Also $y\ge1/2$,
$xy\ge5/36$ and $d_0^2\le1/3$ give
\[
 \frac{4G_*^2}{ps}=\frac{xE^2+ZB}{y}
 \le\tfrac{25}{64}+\tfrac54\ell+\tfrac{12}5\ell .
\]
Combining these estimates with
$m_{01}/(ps)\ge4-22\ell/27-23r/18$ from \eqref{eq:m01bounds},
and rounding the coefficients up, gives
\[
 4\le 5v^2+\tfrac43r
        +(1-\ell)(\tfrac18+\tfrac53 r)+\tfrac74\ell .
\]
The right side is affine in $\ell$ and convex in $r$ on each side
of $1/2$. The values at $\ell=0,1$ and $r=0,1/2,1$ are all
less than four. This contradiction proves the proposition.
\end{proof}

\section{Completing the comparison}\label{sec:finish}
By Propositions~\ref{prop:betabound} and~\ref{prop:ularge},
\[
 (u,\ell)\in\mathcal D=
 \{1/2\le u\le1,\ 0\le\ell\le1,\ \beta=u\ell\le2/3\}.
\]
In particular $x<1/8$ by \eqref{mp:xbound}. It remains to use
both upper bounds in \eqref{mp:triple}. The first gives a sharper
bound for $x$ as a function of $u,\ell$. We insert this in the
second bound, in the form \eqref{eq:tracebound}.

\begin{lemma}\label{lem:envelope}
We have
\begin{equation}\label{eq:envelope}
 x<X_*:=\frac{1+\ell}{12}-\frac{u}{14},\qquad p<uX_*\le1/12.
\end{equation}
\end{lemma}
\begin{proof}
We choose an affine upper bound so that concavity in each variable
will suffice. Since $uX_*=u/12-u^2/14+\beta/12$, completing the
square gives $uX_*<1/12$. Suppose $X_*\le1/8$, as otherwise
the claim follows already. Lemma~\ref{lem:slope} gives
$t\le9ap/8$. Thus in \eqref{mp:F} we may replace $5/4$ by $9/8$
wherever the slope was used, including in $J$. The resulting
function is concave in $x$ up to $1/8$ and positive at $1/8$.
It suffices to show it is positive at $X_*$. Dividing by $X_*$
and using $X_*\le1/8$, $uX_*\le1/12$ gives the lower bound
\[
 \tfrac78(M_0-3au/16)-
 \frac{(1+3a/128)^2/27+(1-b+3a/64)^2/4}{u^2 X_*}.
\]

This expression is positive throughout $\mathcal D$. Indeed at fixed
$u$ it is concave in $\ell$. The numerators that are squared are
nonnegative convex functions and $X_*$ is positive and affine, so
use convexity of $(v,w)\mapsto v^2/w$ for $w>0$. Along $\ell=0,1$
it is concave in $u$ as well. For the first term use
$\partial_u^2 M_0=-2\ell/b^3$ at fixed $\ell$. In the quotient,
divide each quantity being squared by $u$ first and use
$(1-b)/u=\ell/(1+b)$. On $u\ell=2/3$ the numerator is constant
and $u^2X_*=u(u+2/3)/12-u^3/14$ is concave. It remains to check
\[
 (u,\ell)=(1/2,0),\ (1,0),\ (1/2,1),\ (2/3,1),\ (1,2/3).
\]
Using \eqref{eq:agmroot} with $r=1-2\beta/3$ gives five rational
lower bounds. The smallest is $287/9216>1/40$, attained at $(1,0)$.
\end{proof}

\begin{proposition}\label{prop:comparison}
If $\Ric_g\le0$, then $\mathcal R(u,\ell)\le0$ for the function
in \eqref{eq:comparison} below.
\end{proposition}
\begin{proof}
With $C_*=16-3u^2$ as before, put
\[
 \begin{aligned}
 N_*&=3-\beta+a/10,\qquad
 &M_*&=4-2\beta-(1+\beta)u\beta,\\
 Z_*&=\tfrac{1+\beta}{4}\ell+\tfrac9{16}(1-3\beta/4)X_*,
 &W_*&=C_*\big(\tfrac49 X_*(1+3X_*)+Z_*/15\big).
 \end{aligned}
\]
Then $N\le N_*$ since $t\le9ap/8$. Convexity in $\beta$ gives
$d_0^2\le(1+\beta)/4$ on $[0,2/3]$ by checking the endpoints.
Also $2d_0 E\le9a/(8+8b)\le\tfrac9{16}(1-3\beta/4)$ since
$(1-b)^2(1+3b)\ge0$. Hence $M_0\ge M_*$ and $Z\le Z_*$.

To bound $W_0$ in \eqref{eq:tracebound}, use the elementary
inequality
\[
 \frac{rs}{r+s}\le \lambda^2 r+(1-\lambda)^2 s\qquad(r,s>0).
\]
Take $r=x$, $s=Z/h(x)$ and $\lambda=2/3$, with the case $Z=0$
immediate. For $0\le x\le1/8$ we have $v^{-2}\le1+3x$ and
$1/(h(x)v^2)\le3/5$ by the formulas in Lemma~\ref{lem:minorbounds}.
This gives $W_0\le W_*$. Since $\ell\ge\beta$ and $X_*\le1/6$,
$Z_*\ge9X_*/16$, so $W_*\ge6X_*$.

By \eqref{eq:imagbound}, $2N(1-\ell)-H_1\ge0$, so replacing
$W_0$ by $W_*$ in \eqref{eq:tracebound} preserves the upper bound.
We retain $-W_*H_1$ and complete a square in $\sqrt{H_1}$.
Since $W_*\ge6X_*>6x$, $Y_0^2\le1-x$ and $s\le u$, we obtain
\[
 2x(Y_0+s\sqrt{H_1})^2-W_*H_1
 \le\frac{2x(1-x)}{1-u^2/3}
 \le(2+u^2)X_*(1-X_*).
\]
By $C_*\le16$ and $E\le9a/16$ we have $C_* E^2/4\le4a^2/3$.
Use these bounds and $2ut\le9au^2X_*/4$ in
\eqref{eq:tracebound}. The result is $\mathcal R(u,\ell)\le0$,
where
\begin{equation}\label{eq:comparison}
 \begin{aligned}
 \mathcal R&=\mathcal P-2N_*(1-\ell)W_* ,\\
 \mathcal P&=(1-X_*)\big[M_*-(2+u^2)X_*\big]
                         -(\tfrac94au^2+\tfrac43 a^2)X_* .
 \end{aligned}
\end{equation}
\end{proof}

\begin{lemma}\label{lem:boundarypositive}
The function $\mathcal R$ is positive on $\mathcal D$.
\end{lemma}
\begin{proof}
Put $z=2u-1$, $f(\ell)=\mathcal R(1/2,\ell)$ and
$g(\ell)=\mathcal R(1,\ell)$. We use the chord joining $f$ and $g$.
The endpoint $g$ can be negative when $\ell>2/3$, so we need a
lower bound for the difference between the polynomial and its chord.
We will show that
\begin{equation}\label{eq:chord}
 \mathcal R(u,\ell)\ge (1-z)f(\ell)+zg(\ell)
                  +z(1-z)(1/4+\ell/6).
\end{equation}
Here is a way to check the inequality directly in
\eqref{eq:comparison}. Write $\mathcal R=\sum_{k=0}^5 r_k(\ell)z^k$.
Subtracting the chord gives $z(1-z)S$, where
\[
 S=-\sum_{j=0}^3 z^j\sum_{k=j+2}^5 r_k(\ell).
\]
For each power of $\ell$ in $S$, collect equal powers of $z$. Since
$0\le z\le1$, a lower bound for each coefficient is its constant
term plus the sum of the negative coefficients of $z,z^2,z^3$.
Substitution from \eqref{eq:comparison} then gives
\[
 S\ge\frac14+\frac{\ell}6+\frac{\ell^2}3-\frac{\ell^3}4-\frac{\ell^4}{12}
  =\frac14+\frac{\ell}6+\frac{\ell^2(1-\ell)(4+\ell)}{12}.
\]
This proves \eqref{eq:chord}.

Both $f$ and $g$ are quartics with negative leading coefficient.
At $\ell=0,1$ we have $f''>10$ and $g''>0$, so the same holds
throughout by concavity of their second derivatives. Also
$20f(4/9)>f'(4/9)^2$. The quadratic lower bound at $4/9$
therefore gives $f>0$. At $\ell=2/3$ direct substitution gives
\[
 f>3/10,\qquad f'>2,\qquad g>1/20,\qquad -13/6<g'<0 .
\]
In particular $g>0$ up to $2/3$.

Finally let $h=\ell-2/3>0$. Since
$u+\ell\le1+u\ell\le5/3$, we have $0\le z\le1-2h$.
The right side of \eqref{eq:chord} is concave in $z$ and positive
at zero. At $z=1-2h$, use $1/4+\ell/6\ge1/3$ and the tangents to
$f,g$ at $2/3$. The resulting lower bound is
\[
 2h(3/10+2h)+(1-2h)(1/20-3h/2)
 =7(h-1/14)^2+1/70>0 .\qedhere
\]
\end{proof}

Proposition~\ref{prop:comparison} and Lemma~\ref{lem:boundarypositive}
contradict each other. This completes the proof of
Proposition~\ref{prop:obstruction}. The reduction in
Subsection~\ref{sec:limit} now proves Theorems~\ref{thm:main}
and~\ref{thm:graph}.

\section*{Acknowledgment}
OpenAI's ChatGPT and Codex assisted with the development of the mathematical
arguments, the verification of calculations, and the preparation and
translation of the manuscript. Various parts of the proofs have been
cross-checked using different methods, including direct derivations,
symbolic computations, and numerical tests, with consistent results.
The authors have reviewed the overall proof strategy and consider it
convincing. These considerations give the authors considerable confidence
in the correctness of the main results, while further verification of
the technical details is ongoing.

\clearpage
\phantomsection\label{sec:notation}
\addcontentsline{toc}{section}{Notation in the rank-one proof}
\markboth{Notation and references}{}
\section*{Notation in the rank-one proof}
The proof is outlined in Subsection~\ref{sec:deduction}. The table uses the
bracket frame and assumes $\Ric_g\le0$. Page numbers point to the
relevant definitions or estimates.

\smallskip
\begingroup
\small
\renewcommand{\arraystretch}{1.29}
\noindent\begin{tabular*}{\linewidth}{@{\extracolsep{\fill}}llr@{}}
\toprule
Notation&Meaning or role&Page\\
\midrule
$G=I+W\mathcal C,\ \mathcal C z=\bar z$ & Metric relative to its Hermitian part & \pageref{sec:frames}\\
$A=\diag(c,1,b),\ c\ge1\ge b>0$ & Bracket matrix in $[z,w]=A(z\times w)$ & \pageref{sec:frames}\\
$P=I-W\bar W,\ D=P^{-1},\ d=\det P$ & Eigenvalues $0<p\le s\le u\le1$ of $P$ & \pageref{sec:frames}\\
$M=A\bar A,\ C=\cof A$ & $N=\tr M,\ n=\tr(PM)$ & \pageref{mp:ric}\\
$H_d=dH,\ K_d\mathcal C=dK\mathcal C$ & Complex linear and antilinear parts of $d\,\Ric$ & \pageref{mp:sq}\\
$X=W\bar A+A\cof W,\ K_i=(K_0)_{ii}$ & $H_d=XPX^*-dK_0\le0$ & \pageref{mp:sq}\\
\midrule
$x=p/u,\ y=s/u$ & The triangle bound gives $x+y>1$ & \pageref{prop:triangle}\\
$a=b^2,\ \beta=1-a,\ t=c^2-1$ & $T=t/p\le5a/4,\ \ell=\beta/u\le1$ & \pageref{lem:slope}\\
$m_{01}=4\tr(C\adj P)-n\tr P$ & Scalar bounded above and below & \pageref{sec:trace}\\
$I=\|PA-A\bar P\|_F/\sqrt2$ & $O=\|WA-AW\|_F/\sqrt2,\ G_*=(c-b)/2$ & \pageref{prop:trace}\\
$B=\beta/p,\ E=(c-1)/p,\ d_0=1/(1+b)$ & $K_s=K_1+K_2,\ K_*=2-\ell(1+1/y)$ & \pageref{eq:Ksbound}\\
$M_0=4-2\beta-4u(1-b)/(1+b)$ & Coefficient in the lower bound for $m_{01}$ & \pageref{eq:m01bounds}\\
\midrule
$L=(1-x)(M_0-2ut)$ & Lower bound for $m_{01}/(pu)$ & \pageref{eq:H1}\\
$Y_0=\sqrt c\,(1-x)(1-y)/x$ & $Z=d_0^2\ell+2d_0Ex$ & \pageref{eq:H1}\\
$z=|D_{13}|^2+|D_{23}|^2$ & $H_1$ and $z$ are bounded together in \eqref{eq:imagbound} & \pageref{eq:imagbound}\\
$X_*=(1+\ell)/12-u/14$ & Upper bound for $x$ in the final comparison & \pageref{eq:envelope}\\
$\mathcal R(u,\ell)$ & Difference between the two bounds in \eqref{eq:comparison} & \pageref{eq:comparison}\\
\bottomrule
\end{tabular*}
\par\endgroup

\begingroup\small\raggedright

\endgroup

\begin{thebibliography}{99}
\setlength{\itemsep}{2pt}\setlength{\parsep}{0pt}
\bibitem{BL} R. Benedetti and P. Lisca, Framing 3-manifolds with bare hands, \emph{Enseign. Math.} \textbf{64} (2018), 395--413. \doi{10.4171/LEM/64-3/4-9}.
\bibitem{Besse} A.~L. Besse, \emph{Einstein Manifolds}, Ergebnisse der Mathematik und ihrer Grenzgebiete (3), vol.~10, Springer, Berlin, 1987. \doi{10.1007/978-3-540-74311-8}.
\bibitem{DLM83} I. Dotti, M.~L. Leite and R.~J. Miatello, M\'etricas con curvatura de Ricci negativa en grupos de Lie simples complejos, in \emph{Res\'umenes de las comunicaciones presentadas a la XXXIII Reuni\'on Anual de la Uni\'on Matem\'atica Argentina}, Rev. Uni\'on Mat. Argentina \textbf{31} (1983), nos.~1--2, \href{https://inmabb.criba.edu.ar/revuma/pdf/v31n1y2/p052-083.pdf\#page=17}{68--69}.
\bibitem{DLM} I. Dotti Miatello, M.~L. Leite and R.~J. Miatello, Negative Ricci curvature on complex simple Lie groups, \emph{Geom. Dedicata} \textbf{17} (1984), 207--218. \doi{10.1007/BF00151509}.
\bibitem{Knapp} A.~W. Knapp, \emph{Lie Groups Beyond an Introduction}, 2nd ed., Progress in Mathematics 140, Birkh\"auser, Boston, 2002. ISBN 0-8176-4259-5. \href{https://www.math.stonybrook.edu/~aknapp/download/Beyond2-clickable.pdf}{Author's PDF}.
\bibitem{LW} E.~A. Lauret and C.~E. Will, Non-solvable Lie groups with negative Ricci curvature, \emph{Transform. Groups} \textbf{27} (2022), 163--179. \doi{10.1007/s00031-020-09582-4}.
\bibitem{JLW} J. Lauret and C.~E. Will, On Ricci negative Lie groups, in \emph{Geometry, Lie Theory and Applications}, Abel Symposia 16, Springer, Cham, 2022, 171--191. \doi{10.1007/978-3-030-81296-6_9}.
\bibitem{LD} M.~L. Leite and I. Dotti de Miatello, Metrics of negative Ricci curvature on $\mathrm{SL}(n,\R)$, $n\ge3$, \emph{J. Differential Geom.} \textbf{17} (1982), 635--641.
\bibitem{Li} Z. Li, Negative Ricci curvature under direct sums and Levi extensions, preprint, 2026. \href{https://arxiv.org/abs/2611.40752}{arXiv:2611.40752}.
\bibitem{Milnor} J. Milnor, Curvatures of left invariant metrics on Lie groups, \emph{Adv. Math.} \textbf{21} (1976), 293--329. \doi{10.1016/S0001-8708(76)80002-3}.
\end{thebibliography}
\end{document}